\documentclass [11pt,reqno]{amsart}
\usepackage{amsmath,amssymb,verbatim,geometry,color}
\usepackage[all]{xy}
\usepackage{mathrsfs}
\usepackage[backref,pagebackref,pdftex,hyperindex]{hyperref}
\usepackage[pdftex]{graphicx}

\usepackage{tikz}
\usepackage{tikz-cd}

\def\XXint#1#2#3{{\setbox0=\hbox{$#1{#2#3}{\int}$ }
\vcenter{\hbox{$#2#3$ }}\kern-.6\wd0}}

\newcommand{\N}{\mathbb{N}}

 \newcommand{\Q}{\mathbb{Q}}
 \newcommand{\R}{\mathbb{R}}
 \newcommand{\Z}{\mathbb{Z}}

\newcommand{\cJ}{\mathcal{J}}

\newcommand{\om}{\omega}
\newcommand{\Om}{\Omega}

\DeclareMathOperator{\mA}{\mathcal{A}}

\DeclareMathOperator{\Capa}{Cap}

\DeclareMathOperator{\codim}{codim}

\DeclareMathOperator{\Exc}{Exc}

\DeclareMathOperator{\Amp}{Amp}

\DeclareMathOperator{\Vol}{Vol}

\DeclareMathOperator{\ord}{ord}

\DeclareMathOperator{\PSH}{PSH}

\DeclareMathOperator{\tr}{tr}

\newcommand{\reg}{\mathrm{reg}}
\DeclareMathOperator{\Ric}{Ric}
\DeclareMathOperator{\sing}{sing}

\newcommand{\ddc}{dd^c}
\newcommand{\dc}{d^c}

\numberwithin{equation}{section}       
\newtheorem{thm}{Theorem}[section]
\newtheorem{prop}[thm] {Proposition}
\newtheorem{defi}[thm] {Definition}
\newtheorem{lem}[thm] {Lemma}
\newtheorem{cor}[thm]{Corollary}
\newtheorem{prop-def}[thm]{Proposition-Definition}

\newtheorem{rmk}[thm]{Remark}

\makeatletter
\newtheorem*{rep@theo}{\rep@title}
\newcommand{\newreptheo}[2]{%
\newenvironment{rep#1}[1]{%
 \def\rep@title{#2 \ref{##1}}%
 \begin{rep@theo}}%
 {\end{rep@theo}}}
\makeatother

\newtheorem{theo}{Theorem}
\newreptheo{theo}{Theorem}

\newreptheo{conjecture}{Conjecture}

\newtheorem{corol}{Corollary}
\newreptheo{corol}{Corollary}

\newreptheo{Defin}{Definition}

 \theoremstyle{plain}
\newtheorem*{namedthm}{\namedthmname}
\newcounter{namedthm}

\makeatletter

\theoremstyle{remark}

 \usepackage{hyperref}
\hypersetup{
    unicode=false,        
    pdftoolbar=true,      
    pdfmenubar=true,       
    pdffitwindow=false,     
    pdfstartview={FitH},    
    pdftitle={On the Calabi-Yau Thm in big cohomology classes},    
    pdfauthor={Trusiani},     
    colorlinks=true,       
   linkcolor=blue,          
    citecolor=blue,        
    filecolor=black,      
    urlcolor=blue}

\title{Smooth Monge-Ampère solutions in big cohomology classes}
\date{} 
\author{Antonio Trusiani}

\address{Mathematical Sciences\\
University of Rome Tor Vergata\\
00133 Rome\\
Italy}
\email{trusiani@mat.uniroma2.it}

\begin{document}

\maketitle


\begin{abstract}
    We establish Laplacian estimates for solutions of degenerate complex Monge-Ampère equations in a big cohomology class $\alpha$. As a consequence, we prove that solutions are smooth on the ample locus when the Monge-Ampère measure is a smooth volume form, thereby extending the regularity conclusion of Yau's Theorem to the big setting. In particular, we obtain closed and positive currents with minimal singularities representing $\alpha$ that are K\"ahler on the ample locus.

    \noindent
    We further study log K\"ahler-Einstein metrics in $\alpha$. In the negatively curved and flat case, we completely characterize their existence in terms of the singularities of the twisted pair $(X,\Delta+\lambda \alpha)$. In the positively curved case, we prove that the existence forces the twisted pair to be Klt, and that every weak log K\"ahler-Einstein metric is in fact a genuine log K\"ahler-Einstein metric.

    \noindent
    The main estimates are obtained by combining a prescribed singularities approach with a classical maximum principle and the existence of Special Fujita Approximations.
\end{abstract}

\section{Introduction}

\noindent
Yau's work on complex Monge-Ampère equations on compact Kähler manifolds \cite{Yau78} was a major milestone in Complex Geometry and opened countless avenues of research.

\noindent
It allows one to prescribe the Ricci curvature within any Kähler class, solving Calabi's Conjecture \cite{Cal57} and showing the existence of Kähler-Ricci flat metrics on the subsequently called Calabi-Yau manifolds. Similarly, it also represents the starting point to investigate the existence of, and study, Kähler-Einstein metrics, cscK metrics and other special metrics. Notably Yau's Theorem has also played an important role in tackling important algebro-geometric problems.

\noindent
After Yau's work it was clear that \emph{degenerate} complex Monge-Ampère equations would become a central topic in the field over the following decades.
For the purposes of the paper, by degenerate equations we mean that the Kähler class can be replaced by a \emph{big class} and that the right-hand side can be a singular positive measure whose density is, for instance, associated with the search for (log) K\"ahler-Einstein metrics.
This setting arises naturally in several geometric applications, and the results of this manuscript may provide useful tools for future work on big cohomology classes and related problems in Complex and Algebraic Geometry.

\subsection{Regularity of weak solutions.}

Following the pioneering work of Bedford and Taylor \cite{BT82, BT87} and subsequent developments, in \cite{BEGZ10} the Monge-Ampère operator has been extended to closed and positive currents through the so-called \emph{non-pluripolar product}. Generalizing Yau's Theorem, in \cite{BEGZ10} \emph{weak} solutions to complex Monge-Ampère equations in big cohomology classes have been produced.

\noindent
More precisely, let $(X,\omega)$ be a compact Kähler manifold of dimension $n$ and fix $\alpha=\{\theta\}$ a big class. Any closed and positive current $T\in \alpha$ can be written as $T=\theta_u:=\theta+\ddc u$\footnote{Here $\dc:=\frac{i}{4\pi}$ so that $\ddc=\frac{i}{2\pi}\partial\bar{\partial}$.} for $u\in \PSH(X,\theta)$ and $\Vol(\alpha)=\sup_{u\in \PSH(X,\theta)}\int_X (\theta+\ddc u)^n>0$ (see Section \ref{sec:Preliminaries} for more details). Given a non-pluripolar measure $\mu$ such that $\mu(X)=\Vol(\alpha)$, the complex Monge-Ampère equation
\begin{equation}
    \label{eqn:MA_Intro}
    \begin{cases}
        (\theta+\ddc u)^n=\mu\\
        u\in \PSH(X,\theta), \sup_X u=0
    \end{cases}
\end{equation}
admits a unique solution \cite[Thm. A]{BEGZ10}.
In the case $\mu$ is a positive volume form, it has been conjectured that $u$ is smooth on the ample locus $\Amp(\alpha)$ (see, for instance, \cite{BEGZ10}, \cite[Question 21]{DGZ16}), where $\Amp(\alpha)$ is the largest Zariski-open set on which smoothness can, in general, be expected. The following simplest version of our main result solves this issue.
\begin{theo}\label{thmA}
    Let $\alpha=\{\theta\}$ be a big class, let $\mu$ be a positive volume form such that $\mu(X)=\Vol(\alpha)$ and let $u\in \PSH(X,\theta)$ be the solution to \eqref{eqn:MA_Intro}. Then $u\in C^\infty(\Amp(\alpha))$.
\end{theo}
\noindent
By standard techniques the current $\theta_u$ is then Kähler on $\Amp(\alpha)$ (cf. Corollary \ref{corA} below).

\noindent
If $\alpha$ is Kähler then $\Amp(\alpha)=X$ and one recovers Yau's Theorem while if $\alpha$ is big and nef then Theorem \ref{thmA} was already known by \cite[Thm. C]{BEGZ10}. For general big classes the local Hölder continuity of the solution on $\Amp(\alpha)$ was known (see \cite[Thm. D]{DDGPKZ14}), while a version of Theorem \ref{thmA} has been very recently and independently claimed in \cite[Cor. 1.1]{GMG26}. As explained in more detail below, our proof of Theorem \ref{thmA} differs completely from the one in \cite{GMG26}.

\noindent
Theorem \ref{thmA} is a special case of the following more general regularity result for degenerate complex Monge-Ampère equations in big cohomology classes.
\begin{theo}[{Theorem \ref{thm:MT}}]\label{thmB}
    Let $\alpha=\{\theta\}$ be a big class, let $\mu=e^{\phi^+-\phi^-}\,\omega^n$ for q-psh functions $\phi^{\pm}$ such that $\mu(X)=\Vol(\alpha)$ and such that $e^{\phi^+-\phi^-}\in L^p(X)$ for some $p>1$, and let $u$ be the solution to \eqref{eqn:MA_Intro}.
    Then there exist positive constants $A_1,A_2$ such that
    \begin{equation}
        \label{eqn:Laplacian_Estimates_Intro}
        \theta_u\leq A_1 e^{-\phi^--A_2\psi}\omega
    \end{equation}
    on $\Amp(\alpha)$, where $\psi$ is a suitable $\theta$-psh function that is smooth on $\Amp(\alpha)$. In particular, if $\phi^+,\phi^-$ are smooth on an open set $U$, then $u\in C^\infty(U\cap \Amp(\alpha))$.
\end{theo}
Let us stress that the function $\psi\in \PSH(X,\theta)$ is fixed, i.e. it does not depend on $\mu$, and hence on the solution $u$. We refer to Theorem \ref{thm:MT} for a precise statement and for details on the dependence of the constants $A_1,A_2$.

\noindent
Although not explicitly expressed, a Laplacian estimate similar to \eqref{eqn:Laplacian_Estimates_Intro} was known in the case of big and nef classes for positive volume forms $\mu$ (see \cite[Sec. 5]{BEGZ10}) and in the case of big and nef classes with bounded potentials for general $\mu=e^{\phi^+-\phi^-}$ (see \cite[Thm. B.1]{BBEGZ19}). Finally, recently in \cite[Thm. 1.1]{GMG26} a similar version of Theorem \ref{thmB} has been proved; we will underline below in the dedicated subsection, the main differences between the two results.

\noindent
Let us stress that the constants $A_1,A_2$ are quite explicit, although in general they may not be optimal. Finding optimal or nearly optimal constants may be useful in future applications.


\subsection{Some Applications}
We now list some consequences of Theorem \ref{thmB} (and Theorem \ref{thmA}).

\subsection*{Calabi's Conjecture in big cohomology classes.}
In line with Yau's work, a first natural geometric application of Theorem \ref{thmA} regards prescribing the Ricci curvature inside big cohomology classes, i.e. the analogue of Calabi's Conjecture for big cohomology classes.
\begin{corol}[{Corollary \ref{thm:Calabi}}]\label{corA}
    Let $\tau\in c_1(X)$ be a smooth closed $(1,1)$-form. Then for any big class $\alpha$ there exists a closed and positive current $T$ with minimal singularities that is Kähler on $\Amp(\alpha)$ and such that 
    \begin{equation}\label{eqn:Calabi_Intro}
        \Ric(T)=\tau.
    \end{equation}
    on $\Amp(\alpha)$.
\end{corol}
\noindent
As the existence of a current $T$ with minimal singularities solving \eqref{eqn:Calabi_Intro} is a consequence of \cite[Thm. A]{BEGZ10}, the novelty of Corollary \ref{corA} lies in the fact that $T$ is Kähler on $\Amp(\alpha)$ and in particular $\Ric(T)$ is classically well-defined over $\Amp(\alpha)$.

\subsection*{\emph{Smooth} currents with minimal singularities.}
Roughly speaking, some big classes can be thought of as compactifications of Kähler classes over Zariski open sets. Namely, some big classes $\alpha$ admit closed and positive currents with minimal singularities that are Kähler over $\Amp(\alpha)$. This is the case, for instance, when the big class is also nef, as a consequence of \cite[Thm. 5.1]{BEGZ10}, or more generally when it admits a Zariski decomposition. However, big classes do not all admit Zariski decomposition (even after passing to some higher model, see \cite{Nak04}, \cite[App. A.2]{Bou04}). Thus, it has been a natural question if for any big class $\alpha$ the set 
$$
\mathcal{R}_\alpha:=\left\{T\in \alpha \text{ positive, closed, with minimal singularities and Kähler over } \Amp(\alpha)\right\},
$$
is non-empty. Following \cite{DGZ16} we call the elements of $\mathcal{R}_\alpha$ \emph{smooth} currents with minimal singularities.
\begin{corol}[{Corollary \ref{cor:Big_Similar_Kähler}}]\label{corB}
    Any big class admits smooth currents with minimal singularities, i.e. the set $\mathcal{R}_\alpha$ is non-empty, and
    \begin{equation}
        \label{eqn:Volume_Intro}
        \Vol(\alpha)=\int_{\Amp(\alpha)}T^n
    \end{equation}
    for any $T\in \mathcal{R}_\alpha$.
\end{corol}
\noindent
It is well-known that $\Vol(\alpha)$ can be expressed as the supremum of currents that are Kähler on $\Amp(\alpha)$ \cite[Thm. 1.4]{Bou02}. However, for general big classes the supremum was not known to be a maximum. Note that the formula \ref{eqn:Volume_Intro} a posteriori does not require introducing the non-pluripolar product and it clearly generalizes what happens in the Kähler setting where $\Amp(\alpha)=X$.

\subsection{(Log) KE metrics}
As already mentioned, complex Monge-Ampère equations are strongly related to special metrics such as the Kähler-Einstein metrics. We adapt the approach used in Theorems \ref{thmA}, \ref{thmB} to describe Kähler-Einstein metrics in big cohomology classes, considering also the twisted log case.

\noindent
More precisely, let $\alpha$ be a big class and let $\Delta$ be an $\R$-divisor, which is not assumed to be effective or antieffective. We say (Definition \ref{defi:Log_KE}, cf. \cite[Def. 2.2]{BG14}) that a closed and positive current $T\in \alpha$ is a \emph{log Kähler-Einstein metric} for the log pair $(X,\Delta)$ if
\begin{itemize}
    \item[i)] $\Ric(T)=\lambda T +[\Delta]$ for $\lambda \in \R$;
    \item[ii)] $\int_X T^n=\Vol(\alpha)$;
    \item[iii)] $T$ is K\"ahler on $\Amp(\alpha)\cap \left(X\setminus\mathrm{Supp}(\Delta)\right)$.
\end{itemize}
By $[\Delta]$ we denote the current of integration along $\Delta$ defined by linearity on the prime divisors in the support of $\Delta$, while we refer to Section \ref{ssec:Calabi} for the definition of Ricci curvature of a set of closed and positive currents. If $\alpha$ is Kähler then one obtains the usual definition of log Kähler-Einstein metrics, and the classical Kähler-Einstein metrics when further $\Delta=0$.
As an immediate consequence of the definition, a necessary condition to have a log Kähler-Einstein metric for $(X,\Delta)$ in the class $\alpha$ is that there exists $\lambda\in \R$ such that
\begin{equation}
    \label{eqn:Coho_Cond}
    c_1(X,\Delta)=\lambda \,\alpha,
\end{equation}
where $c_1(X,\Delta):=c_1(X)-\{\Delta\}=-\{K_X+\Delta\}$. In particular, the condition $(ii)$ in Definition \ref{defi:Log_KE}, i.e. $T$ having full Monge-Ampère mass, reads as $\int_XT^n=\Vol\left(\frac{1}{\lambda}c_1(X,\Delta)\right)$ when $\lambda\neq 0$. Note also that $\Amp(\alpha)\cap \left(X\setminus \mathrm{Supp}(\Delta)\right)$ is the biggest Zariski open set where smoothness can generally be requested. Furthermore, it is worth underlining that any log Kähler-Einstein metric $T\in \alpha$ defines a bona fide Kähler-Einstein metric on $\Amp(\alpha)\cap \left(X\setminus\mathrm{Supp}(\Delta)\right)$.

\noindent
The sign on $X\setminus \mathrm{Supp}(\Delta)$ of the Ricci curvature splits the problem into three main cases based on the sign of $\lambda$. Similarly to the K\"ahler setting, the singularities of the pair $(X,\Delta)$ play a key role in determining the existence of log K\"ahler-Einstein metrics. However, in the big setting, the (singularities of the) class $\alpha$ will in general contribute to the argument, leading to the necessity of considering \emph{twisted log pairs} $(X,\Delta+\lambda \alpha)$. We refer to Definition \ref{defi:Twisted_Sing_Pairs} for the notions of \emph{log canonical, Klt} for such pairs, borrowing nomenclature from Birational Geometry. 
\smallskip

\noindent
In the case $\lambda=0$ we prove a complete characterization of log Kähler-Einstein metrics.
\begin{theo}[{Theorem \ref{thm:CY_Case}}]\label{thmC}
    Let $\alpha$ be a big cohomology class and let $(X,\Delta)$ be a log pair such that $c_1(X,\Delta)=0$.    
    Then $\alpha$ admits a unique log Kähler-Einstein metric for $(X,\Delta)$ if and only if $(X,\Delta)$ is Klt. Moreover in such case the current has minimal singularities.

    \noindent
    In particular, if $X$ is Calabi-Yau, i.e. $c_1(X)=0$, then any big cohomology class admits a unique Ricci-flat Kähler-Einstein metric with minimal singularities.
\end{theo}
\noindent
Theorem \ref{thmC} was known in the big and nef case as a consequence of \cite[Thm. 5.1]{BEGZ10}, and these subcases are central to studying singular Calabi-Yau varieties (see for instance \cite[Thm. 7.12]{EGZ09}, \cite[Cor. 1.1]{Paun08}, \cite[Rem. 3.2]{CGGN22}). Clearly, if the class $\alpha$ admits a Zariski decomposition, even on a higher model, then Theorem \ref{thmC} would reduce to the big and nef case. This is, for instance, the case of integral classes on smooth projective varieties, as can be proved starting from the finite generation argument in \cite[Cor. 3.7, Thm. 4.5]{KKL16} (based on \cite{CL12, CL13}). However, Theorem \ref{thmC} does not rely on such birational-geometric results, and it also holds for transcendental classes on non-projective K\"ahler manifolds.
\smallskip

\noindent
In the case $\lambda>0$, some algebro-geometric obstructions are expected for the existence of positively curved log K\"ahler-Einstein metrics, as the (log) Fano case shows. In this setting, we get the following result.
\begin{theo}[{Theorem \ref{thm:Fano}}]\label{thmD}
    Let $\alpha$ be a big cohomology class and let $(X,\Delta)$ be a log pair such that $c_1(X,\Delta)=\lambda\alpha$ for $\lambda>0$. 
    \begin{itemize}
        \item[(i)] If there exists a closed and positive current $T\in \alpha$ such that $\Ric(T)=\lambda T+[\Delta]$ then the twisted log pair $(X,\Delta+\lambda \alpha)$ is Klt.
        \item[(ii)] Any \emph{weak} log K\"ahler-Einstein metric for $(X,\Delta)$ is a log K\"ahler-Einstein metric for $(X,\Delta)$. Moreover $T$ has minimal singularities. 
    \end{itemize}
\end{theo}
\noindent
Here, a weak log K\"ahler-Einstein metric $T$ means a closed and positive current with full Monge-Ampère mass in $\alpha$ such that $\Ric(T)=\lambda T+[\Delta]$.

\noindent
The first point extends what was known in the K\"ahler setting, and shows how the singularities of the class $\alpha$ may prevent the existence of log K\"ahler-Einstein metrics. In the case of $\Delta=0$, this necessary condition was already observed in \cite{DR22}, where the authors further investigated algebro-geometric notions for the existence of these special metrics. Similarly, in \cite{DZ22}, the existence of log K\"ahler-Einstein metrics has been connected to a generalized notion of $K$-stability. It is then worth recalling that in \cite{Xu22} the existence of these metrics has been shown to force the ring associated with the pair $(X,\Delta)$ to be finitely generated. Thus, on a suitable higher model, these log K\"ahler-Einstein metrics reduce to log K\"ahler-Einstein metrics on a big and nef class and the regularity of point $(ii)$ can be deduced from \cite[Thm. 5.1]{BEGZ10}. However, again, we do not rely on any birational-geometric reduction in Theorem \ref{thmD}, since we prove the regularity of weak log K\"ahler-Einstein metrics directly on $X$ by pluripotential-theoretical techniques.
\medskip

\noindent
Finally, in the case $\lambda<0$ we obtain the following optimal result that completely characterizes the existence of negatively curved log K\"ahler-Einstein metrics on big cohomology classes of compact K\"ahler manifolds, further justifying our definition of twisted log pairs.
\begin{theo}[{Theorem \ref{thm:General_Type}}]\label{thmE}
    Let $\alpha$ be a big cohomology class and let $(X,\Delta)$ be a log pair such that $c_1(X,\Delta)=\lambda\alpha$ for $\lambda<0$. Then $\alpha$ admits a unique log K\"ahler-Einstein metric for $(X,\Delta)$ if and only if the twisted log pair $(X,\Delta+\lambda\alpha)$ is log canonical.

    \noindent
    In particular, if $X$ is of general type then it admits a unique K\"ahler-Einstein metric.
\end{theo}
\noindent
This result extends \cite[Thm. C]{BG14} where the big and nef case was investigated. Moreover, as observed in \cite{BG14}, if $(X,\Delta)$ is Klt and $X$ is projective then the renowned finite generation result of \cite[Cor. 1.2]{BCHM10} yields a birational-geometric reduction useful to deduce the big case from the big and nef class on a higher model (cf. \cite[Cor. D]{EGZ09}). However, Theorem \ref{thmE} does not rely on such results and it further extends them in the following cases: $(X,\Delta)$ log canonical but not Klt and $\alpha$ big but not nef; $(X,\Delta)$ Klt but not projective and $\alpha$ big but not nef; $(X,\Delta+\lambda \alpha)$ log canonical but $(X,\Delta)$ not log canonical. Indeed, regarding the last point, observe that, when $\alpha$ is big and not nef, the singularities of $\alpha$ can help to get log K\"ahler-Einstein metrics for not log canonical pairs $(X,\Delta)$. Note also that, for general log canonical twisted pair $(X,\Delta+\lambda\alpha)$, the associated Monge-Ampère density need not belong to $L^p$ for any $p>1$; this is a non-trivial technical difficulty that is not present in Theorems \ref{thmB}, \ref{thmC}, \ref{thmD}, and it shows how the arguments in the paper are flexible enough to be extended in some geometric situations to only integrable Monge-Ampère densities.  
\medskip

\noindent
Finally, it is also worth mentioning that we obtain explicit Laplacian estimates respectively on $\Amp(\alpha)$ for the log K\"ahler-Einstein metrics of Theorems \ref{thmC}, \ref{thmD}, and on $\Amp(\alpha)\cap \left(X\setminus \mathrm{Supp}(\Delta)\right)$ for the log K\"ahler-Einstein metrics of Theorem \ref{thmE} (see Remark \ref{rmk:LKE}).





\subsection{Strategy of the proofs}
Let us discuss the proof of Theorem \ref{thmB} in the easiest case when $\phi^+-\phi^-=:\phi$ is a smooth function. Any big class can be approximated by K\"ahler classes $\{\om_k\}$ on higher models $p_k:Y_k\to X$, in such a way that $\Vol(\{\om_k\})\to \Vol(\alpha)$ as $k\to +\infty$ and $\{\om_k\}+\{E_k\}=p_k^*\alpha$ for effective $\R$-divisors $E_k$. This is a K\"ahler version of the renowned Fujita Approximation \cite{Fuj94}. Moreover, the modifications $p_k$ can be chosen to be biholomorphisms over $\Amp(\alpha)$. One can then \emph{lift} the measure $\mu$ on $Y_k$ and try to establish uniform Laplacian estimates on $Y_k\setminus \Exc(p_k)$ for approximating Monge-Ampère equations in K\"ahler classes. More precisely, a natural strategy is to study the solutions of
\begin{equation}\label{eqn:INT1}
    \begin{cases}
    \om_{k,v_k}^n=c_k e^{\phi\circ p_k+\phi_{Y_k/X}}\om_k^n,\\
    v_k\in \mathcal{H}_{\om_k}, \sup_{Y_k} v_k=0,
    \end{cases}
\end{equation}
where $\om_{k,v_k}:=\om_k+\ddc v_k$, $\mathcal{H}_{\om_k}$ is the space of K\"ahler potentials, $\phi_{Y_k/X}$ encodes the singularities of the relative canonical bundle $K_{Y_k/X}$, while $c_k:=\Vol(\{\om_k\})/\Vol(\alpha)$ is a normalizing constant. In other words, we have that $\mu_k:=c_ke^{\phi\circ p_k+\phi_{Y_k/X}}\om_k^n$ coincides with $c_k\mu$ over $Y_k\setminus \Exc(p_k)\overset{p_k}{\simeq }\Amp(\alpha)$. Roughly speaking, one of the main problems in obtaining uniform Laplacian estimates for $\om_{k,u_k}$ is due to the \emph{change in the geometry} as our underlying K\"ahler variety has changed. A starting idea is then to translate \eqref{eqn:INT1} into complex Monge-Ampère equations \emph{with prescribed singularities} (see subsection \ref{ssec:CMAPS} and references therein) in the same cohomology class $\alpha$. Indeed, the Fujita Approximation can be interpreted in terms of particular $\theta$-psh functions $\varphi_k$ with analytic singularities (cf. \cite{DNTT24, Tru26, Tru26b}) and \eqref{eqn:INT1} is equivalent to
\begin{equation}
    \begin{cases}
        \theta_{u_k}^n=c_ke^{\phi}\om^n,\\
        u_k\in \PSH(X,\theta),\sup_X u_k=0, u_k-\varphi_k \in L^\infty(X).
    \end{cases}
\end{equation}
The key point of Theorem \ref{thmB} then consists of producing uniform estimates 
\begin{equation}\label{eqn:Goal!}
    \theta_{u_k}\leq C_1e^{-C_2\psi}\om
\end{equation}
where $\psi$ is a suitable $\theta$-psh function such that $\theta_{\psi}=\omega+[F]$ for $F$ effective $\R$-divisor such that $\mathrm{Supp}(F)=X\setminus \Amp(\alpha)$ (this function exists after possibly passing to a higher model). As explained in more detail in the proof of Theorem \ref{thmB}, assuming that the sequence of functions $\{\varphi_k\}_{k\in \N}$ encoding the Fujita Approximation satisfies $\varphi_k\geq a \psi+O(1)$ for a constant $0<a<1$ for any $k\in \N$, it then follows from a classical maximum principle argument that a first estimate $\theta_{u_k}\leq C_k e^{-C_2\psi}\om$ for any $k\in\N$, for constants $C_k$ that are not necessarily uniform, yields \eqref{eqn:Goal!}. By Laplacian estimates for the associated complex Monge-Ampère equation \eqref{eqn:INT1} in the K\"ahler setting, we then have, over $Y_k\setminus \Exc(p_k)\overset{p_k}{\simeq }\Amp(\alpha)$,
\begin{equation}\label{eqn:INT2}
    \theta_{u_k}=\om_{k,v_k}\lesssim \om_k=\theta_{\varphi_k}\lesssim e^{-\phi_{Y_k/X}}\om,
\end{equation}
where the last estimate follows from the Monge-Ampère equation $p^*_k\om^n\simeq e^{\phi_{Y_k/X}}\om_k^n$. It then remains to control $\phi_{Y_k/X}$ by $\psi$, or equivalently, to find a uniform constant $C>0$ such that $K_{Y_k/X}\leq C p_k^*F$ for any $k\in\N$ as divisors. Hence, following \cite{Tru26, Tru26b}, the key new ingredient is the possibility of choosing a suitable \emph{Special Fujita Approximation} encoded by a sequence of functions with analytic singularities $\{\varphi_k\}_{k\in\N}$ such that $\varphi_k\geq a\psi+O(1)$ for any $k\in\N$ where $0<a<1$ and such that $K_{Y_k/X}\leq Cp_k^*E$ for any $k\in\N$ where $C>0$ is uniform and where $p_k:Y_k\to X$ is the \emph{normalized blow-up} of the associated ideal sheaf (cf. Theorem \ref{thm:Fujita_New}). However, although $p_k^*\theta_{\varphi_k}=\om_k+[E_k]$ for $\om_k$ K\"ahler and $E_k$ effective $\R$-divisor, the first inequality in \eqref{eqn:INT2} is not known since the variety $Y_k$ is only a normal K\"ahler space. Furthermore, the inequality $K_{Y_k/X}\leq Cp_k^*E$ is intended as Weil $\R$-divisors, and the potential $\phi_{Y_k/X}$ for $[K_{Y_k/X}]$ may not have an exact analog in this setting. To overcome such difficulties, we generalize one of the main results in \cite{CCHSTT25} (Theorem 1.2 in that paper), obtaining the following result of independent interest.
\begin{theo}[{Theorem \ref{thm:Y}}]\label{thmF}
    Let $(X,\om_X)$ be a compact normal K\"ahler space endowed with a smooth K\"ahler metric $\om_X$. Suppose that $u\in\PSH(X,\om_X)\cap L^\infty(X)$ is such that $\om_{X,u}^n=e^{v-w}\om_X^n$ where
    \begin{itemize}
        \item[i)] $u$ is smooth on $X\setminus \mathrm{Supp}(D)$ for a divisor $D$ whose support contains $X^{\sing}$;
        \item[ii)] $v\in \PSH(X,C_1\om_X)$, $v-w\in L^1(\om_X)$ and $e^{v-w}\in L^p(\om_X)$ for some $p>1$; 
        \item[iii)] $v\in C^\infty(X\setminus\{v=-\infty\})$ where $X^{\sing}\subset \{v=-\infty\}\subset \mathrm{Supp}(D)$ if $\{v=-\infty\}$ is not empty;
        \item[iv)] $\Ric(\om_{X,u})\geq -A(\om_{X,u}+\om_X)-\ddc v$ on $X^{\reg}$ for some $A>0$.
    \end{itemize}
    Then there exists a constant $C_2>0$ such that $\om_{X,u}\geq C_2e^{v} \om_X$.
\end{theo}
\noindent
\cite[Thm. 1.2]{CCHSTT25} can be recovered by taking $v$ constant. The proof of this version follows the same strategy as in \cite{CCHSTT25} passing through a tame approximation of $\om_{X,u}$ and exploiting the properties of the Heat kernel.

\noindent
Theorem \ref{thmF} together with the properties of the chosen Special Fujita Approximation allow us to establish the desired uniform Laplacian estimate $\theta_{u_k}\lesssim e^{-C_2\psi}\om$ (see Theorem \ref{thm:Lap_PreSingb_New}), which, as mentioned above, represents the key intermediate result for the proof of Theorem \ref{thmB}.

\noindent
The proofs of Theorems \ref{thmC} and \ref{thmD} are then quite standard once Theorem \ref{thmB} is achieved. Instead, the proof of Theorem \ref{thmE} is more involved, mostly because the associated Monge-Ampère densities are in $L^1$ but not in $L^p$ for any $p>1$. In some parts of the proof we adapt the arguments in \cite{BG14} to our setting together with a uniform $L^\infty$-control on solutions to the approximating Monge-Ampère equations (see Lemma \ref{lem:VeryImp}). It is worth stressing that the key uniform Laplacian estimates for the solutions of the approximating Monge-Ampère equations (whose densities are in $L^p$ for smaller and smaller $p>1$) hold mainly because the constant $A_2$ appearing in Theorem \ref{thmB} \emph{does not} depend on the $L^p$-integrability of the density.

\subsection{Comparison with \cite{GMG26}}
As mentioned above, very recently in \cite{GMG26}, Theorem \ref{thmA} has been independently proved as a consequence of their main result: \cite[Thm. 1.1]{GMG26}. Let us explain the differences between Theorem \ref{thmB} and \cite[Thm 1.1]{GMG26}. In the latter, the authors assumed to have an open Zariski set $U=X\setminus Z\subset \Amp(\alpha)$ and that there exists $\phi\in \PSH(X,\theta)\cap C^{\infty}(U)$ such that $\theta_{\phi}$ is a \emph{K\"ahler current} with analytic singularities precisely along $Z$ and that its pullback on a suitable resolution locally writes as a logarithmic normal-crossing function plus a smooth remainder. Then they assumed that the measure $\mu=e^{F}\om^n$ such that $\mu(X)=\Vol(\alpha)$ satisfies
\begin{itemize}
    \item[i)] $e^F\in L^p(\om^n)$ for some $p>1$;
    \item[ii)] $F\in C^{0,\beta}_{\mathrm{loc}}(U)$ for some $0<\beta<1$;
    \item[iii)] $F=\phi^+-\phi^-$ for $\phi^\pm$ q-psh and $F_{-}\in L^\infty_{\mathrm{loc}}(U)$.
\end{itemize}
With these hypotheses, the authors proved that the solution to the complex Monge-Ampère equation belongs to $C^{2,\alpha}_{\mathrm{loc}}(U)$ for all $0<\alpha<\beta$.

\noindent
The hypotheses of Theorem \ref{thmB} are weaker than those in \cite[Thm. 1.1]{GMG26}, as we require neither the existence of the open Zariski set $U$, nor the existence of the function $\phi$, nor the regularity of $F$, nor the fact that $\phi^-$ is bounded on such a Zariski open set. Moreover, our result produces a global Laplacian estimate on $\Amp(\alpha)$ while their result establishes $C^{2,\alpha}_{\mathrm{loc}}(U)$-regularity.

\noindent
In \cite[Thm. 1.1]{GMG26} the authors also replaced $(iii)$ with
\begin{itemize}
    \item[iii)'] $\Delta_\om F\geq -C e^{-B\phi}$ distributionally on $U$ for constants $B,C>0$. 
\end{itemize}
Such a case has not been investigated in the present paper, although the strategy proposed seems quite adaptable to many other situations, as for instance the proof of Theorem \ref{thmE} suggests (where the Monge-Ampère density does not belong to $L^p$ for any $p>1$).
\medskip

\noindent
More importantly, the two papers are independent and the strategies completely different.

\noindent
As better explained in \cite{GMG26}, they start from a quantitative exhaustion $\{\Omega_j\}_{j\in\N}$ of $U$, induced by $\phi$, and regularize auxiliary global potentials using Demailly's regularization combined with the Kiselman-Legendre transform. They then construct smooth strict subsolutions via Richberg's technique and use them as boundary data for auxiliary Dirichlet Monge-Ampère problems on each $\Omega_j$. Finally, on each exhaustion domain $\Omega_j$, they establish gradient and trace estimates that allow them to pass to the limit and conclude the proof.

\noindent
The aforementioned strategy of this paper, instead, always works \emph{globally} (i.e., on Zariski open subsets). Moreover, modulo the auxiliary result of Theorem \ref{thmF}, the known $L^\infty$-estimates for solutions of complex Monge-Ampère equations and the convergence result of solutions in the prescribed singularities setting (see Theorem \ref{thm:Stability}), it essentially only exploits and needs two ingredients: the existence of Special Fujita Approximations and a maximum principle argument.

\subsection{Structure of the paper} To make the paper as self-contained as possible, Section \ref{sec:Preliminaries} recalls the necessary preliminaries. Section \ref{sec:An_Sing} introduces \emph{K\"ahler} analytic singularities and establishes a useful Laplacian estimate. Then, Section \ref{ssec:Reg_PreSing} proves Theorem \ref{thmF}, deriving Laplacian estimates in the prescribed singularities setting (Theorem \ref{thm:Lap_PreSingb_New}). Section \ref{sec:Main} is the core of the manuscript where Theorem \ref{thmB} (and hence Theorem \ref{thmA}) is proved. Section \ref{sec:Applications} briefly derives Corollaries \ref{corA}, \ref{corB}. Finally, Section \ref{sec:Log_KE} considers the log K\"ahle-Einstein problem in the big setting and Theorems \ref{thmC}, \ref{thmD}, and \ref{thmE} are shown.

\subsection{AI disclosure} The author used the free version of ChatGPT for language editing, mainly to check grammar and typos. All mathematical arguments and statements are the sole responsibility of the author and were developed without the use of AI.

\subsection{Acknowledgments}
The author gave talks in 2025 at the \emph{\textquotedblleft Aarhus-Gothenburg Complex Geometry Seminar (Meeting V)\textquotedblright} in Göteborg and at the workshop \emph{\textquotedblleft Workshop on Singular canonical Kähler metrics on compact and non-compact manifolds\textquotedblright} in Budapest, announcing preliminary proofs of Theorems \ref{thmA} and \ref{thmB}. Shortly before posting the paper on arXiv, the author discovered a gap, which arose essentially from the lack of Special Fujita Approximations. The author apologizes to the participants to such workshops and thanks them for their attention.

\noindent
The author is supported by the \emph{\textquotedblleft Programma per giovani ricercatori Rita Levi Montalcini\textquotedblright}\, of MUR and he is also a member of the GNSAGA group of INDAM.

\section{Preliminaries}\label{sec:Preliminaries}
\noindent
Let $\alpha\in \mathrm{H}^{1,1}(X,\R)$ be a cohomology class on an $n$-dimensional Kähler manifold $(X,\omega)$, and denote by $\theta$ a smooth and closed $(1,1)$-form representing $\alpha$. 
\smallskip

\noindent
A function $u:X\to \R\cup\{-\infty\}$ is said to be \emph{quasi-plurisubarmonic} (q-psh) if locally $u=_{\mathrm{loc}}g+\phi$ for a smooth function $g$ and a plurisubharmonic function $\phi$. This set of functions is naturally endowed with the $L^1$-topology and the partial order $u\preccurlyeq v$ if $u\leq v+C$ for a constant $C$.
We denote by $\PSH(X,\theta)$ the set of all $\theta$-psh functions, i.e. all q-psh functions such that $\theta_u:=\theta+\ddc u\geq 0$ in the weak sense of positive currents. Any closed and positive current $T\in \alpha$ can be written as $T=\theta+\ddc u$ for $u\in \PSH(X,\theta)$.

\noindent
A class $\alpha$ is said to be \emph{pseudoeffective} (psef) if $\PSH(X,\theta)\neq \emptyset$, while it is said to be \emph{big} if there exists $\varepsilon>0$ such that $\PSH(X,\theta-\varepsilon\omega)$ is not empty. In other words, big classes admit \emph{Kähler currents}, i.e. closed and positive currents $T$ such that $T\geq \varepsilon\omega$ for some $\varepsilon>0$. If $\alpha$ is integral, i.e. $\alpha=c_1(L)$ for a line bundle $L\to X$ where $X$ projective, then $\alpha$ is big (resp. psef) if and only if $L$ is big (resp. psef). We refer to \cite{DemNotes, GZ17} and references therein for some developments in pluripotential theory on compact Kähler manifolds.
\smallskip

\noindent
From now on we assume that $\alpha=\{\theta\}$ is a big class, unless otherwise specified.

\subsection{Lelong numbers and Siu Decomposition}\label{ssec:Lelong_Siu}
The Lelong number of a q-psh function $u$ at a point $x$ is defined as
\begin{equation}
    \label{eqn:lelong}
    \nu(u,x):=\sup\left\{c\geq 0\, : \, u(z)\leq c\log\lVert z-x \rVert^2+O(1) \text{ near }x\right\}.
\end{equation}
Similarly, the Lelong number of a q-psh function $u$ along a prime divisor $D$ is given by
$$
\nu(u,D):=\inf_{x\in D}\nu(u,x).
$$
A result of Siu \cite{Siu74} says that $\mathrm{E}_c(u):=\left\{x\in X\, : \, \nu(u,x)\geq c\right\}$ is an analytic set  for any $c>0$. Thus
$
\mathrm{E}_+(u):=\cup_{c>0}\mathrm{E}_c(u)
$
is a countable union of analytic sets, and for any fixed prime divisor $D$, $T=\theta_u-\nu(u,D)[D]$ is a closed and positive current such that $\nu(T,D)=0$ (see also \cite[Prop. III.(8.16)]{DemNotes}). Moreover, there exists a closed and positive current $R$ such that $\codim \mathrm{E}_c(R)>1$ for any $c>0$ and such that
\begin{equation}
    \label{eqn:Siu}
    \theta_u=R+\sum_D \nu(u,D)[D].
\end{equation}
Here $\nu(u,D)>0$ for at most a countable family of prime divisors $D_j$ and the series $\sum_j \nu(u,D_j)[D_j]$ weakly converges in the sense of currents \cite[III.(8.16)]{DemNotes}.
The formula \eqref{eqn:Siu} is known as Siu Decomposition of $\theta_u$. Let us stress that $\mathrm{E}_c(u), \mathrm{E}_{+}(u)$ do not depend on the choice of the smooth form $\theta$, i.e. they descend to the space of currents in $\alpha$. Therefore we will conveniently use the notation $\mathrm{E}_c(T):=\mathrm{E}_{c}(u)$, and similarly for $\mathrm{E}_+$, for a current $T=\theta_u$.

\subsection{The Ample \& non-Kähler loci}
\label{ssec:Ample_Locus}
The \emph{Ample locus} of a class $\alpha=\{\theta\}$ is defined as
\begin{equation*}
    \label{eqn:Ample}
    \Amp(\alpha):=\left\{x\in X\, : \, \exists\, U\ni x \text{ open set and a Kähler current } T\in \alpha \text{ that is Kähler on } U \right\}
\end{equation*}
if $\alpha$ is big and as $\emptyset$ otherwise. In other words, it is the set of points for which there exists $ u\in \PSH(X,\theta-\varepsilon\omega)\cap C^\infty(U)$ for some open set $U\ni x$ and some $\varepsilon>0$. The \emph{non-Kähler locus} of $\alpha$ is then given as
$
\mathrm{E}_{\mathrm{nK}}(\alpha)=X\setminus \Amp(\alpha).
$
The non-Kähler locus, and implicitly also its complementary, first appeared in \cite[Def. 3.16]{Bou04}. The definitions given above coincide with the original ones thanks to \cite[Thm. 3.17]{Bou04}, where it was also proved that $\mathrm{E}_{\mathrm{nK}}(\alpha)$ is a proper analytic set if $\alpha$ is big.

\subsection{Non-pluripolar product and Volume}\label{ssec:NP_Vol}
The pioneering work of Bedford and Taylor \cite{BT82, BT87} showed how to construct the wedge products of locally bounded plurisubharmonic functions by approximation through decreasing sequences of smooth psh functions.
In \cite{BEGZ10} the authors extended such product to local plurisubharmonic functions $u_j$, possibly unbounded, by considering the non-decreasing weak limit in $k$ of 
$
\mathbf{1}_{\cap_j\{ u_j>-k \}}\bigwedge_{j=1}^p \ddc \max(u_j, -k),
$
and proved that, given $\theta_1,\dots,\theta_p$ smooth closed $(1,1)$-forms and $u_j\in\PSH(X,\theta_j)$, the non-decreasing sequence of currents
$$
\mathbf{1}_{\cap_j\{u_j>V_{\theta_j}-k\}}\left(\theta_1+\ddc \max(u_1,V_{\theta_1}-k)\right)\wedge \cdots \wedge\left(\theta_p+\ddc \max(u_p,V_{\theta_p}-k)\right)
$$
converges weakly to a closed and positive $(p,p)$-current: the \emph{non-pluripolar product}
$
\langle \theta_{1,u_1}\wedge \cdots \wedge \theta_{p,u_p}\rangle.
$
By a slight abuse of notation, throughout the paper we will simply denote by $ \theta_{1,u_1}\wedge \cdots \wedge \theta_{p,u_p}$ the non-pluripolar product. As the name suggests such an extended version of the wedge product puts no mass on pluripolar sets. If $p=n$ we get the mixed Monge-Ampère measure $\theta_{1,u_1}\wedge \cdots \wedge \theta_{n,u_n}$ as a positive Borel measure. In particular, if $\theta_j=\theta, u_j=u$ for any $j=1,\dots, n$, then we obtain the (non-pluripolar) Monge-Ampère operator
$\PSH(X,\theta)\ni u\longrightarrow \theta_u^n.
$
Importantly, the total mass of such operator respects the partial order $\preccurlyeq$, i.e. 
$
 \int_X \theta_v^n\leq\int_X \theta_u^n
$ if $v\preccurlyeq u$ (see \cite[Thm. 1.2]{WN17}). Hence,
$$
\Vol(\alpha):=\sup_{u\in \PSH(X,\theta)}\int_X \theta_u^n = \int_X \theta_{V_\theta}^n,
$$
where $V_\theta:=\left(\sup\{u\in \PSH(X,\theta)\, u\leq 0\}\right)^*\in \PSH(X,\theta)$ is the largest non-positive $\theta$-psh function. Here the star is for the upper semicontinuous regularization. We refer to \cite[Def. 1.3]{Bou02} for the original definition of the volume of a big (more generally, psef) class and to \cite[Prop. 1.18]{BEGZ10} for a proof of the equivalent definition in terms of the non-pluripolar product. It can also be proved that the volume function is continuous on the pseudoeffective cone \cite[Cor. 4.11]{Bou02} and that $\Vol(\alpha)>0$ if and only if $\alpha$ is big \cite[Thm. 4.7]{Bou02}.

\subsection{Complex Monge-Ampère equations}\label{ssec:CMA}
Functions $u\in \PSH(X,\theta)$ with \emph{minimal singularities}, i.e. such that $V_\theta\preccurlyeq u$, satisfy
$
V_u:=\int_X\theta_u^n=\Vol(\alpha).
$
The converse is in general false, namely there are functions in $\PSH(X,\theta)$ with \emph{full Monge-Ampère mass} that do not have minimal singularities. The set of $\theta$-psh functions with full Monge-Ampère mass is quite large as every non-pluripolar positive measure $\mu$ with $\mu(X)=\Vol(\alpha)$ can be expressed as Monge-Ampère measure of a function $u\in\PSH(X,\theta)$, i.e. the complex Monge-Ampère equation
\begin{equation}
    \label{eqn:MA_AbsoluteOld}
    \begin{cases}
        \theta_u^n=\mu\\
        u\in \PSH(X,\theta),\sup_X u=0    
    \end{cases}
\end{equation}
admits a unique solution as proved in \cite[Thm. A]{BEGZ10}. Furthermore, when $\mu$ has $L^p(\om^n)$-density then the solution to \eqref{eqn:MA_AbsoluteOld} can be proved to have minimal singularities \cite[Thm. B]{BEGZ10} (following the pioneering works \cite{Kol03,Kol05}). See the extension below of Theorem \ref{thm:CMAeqnPS} for the dependence on the constant $C$ such that $u\geq V_\theta-C$. If moreover $\alpha=\{\theta\}$ is nef and $\mu$ is a positive volume form, then \cite[Thm. C]{BEGZ10} shows the smoothness on $\Amp(\alpha)$ of any solution of the associated complex Monge-Ampère equation.

\subsection{Prescribed singularities}
Following \cite{RS05}, in \cite{RWN14} the authors introduced the operator
$$
\PSH(X,\theta)\ni u\longrightarrow P_\theta[u]:=\left(\sup\left\{v\in \PSH(X,\theta)\, : \, v\leq 0, v\preccurlyeq u\right\}\right)^*
$$
where the star is for the upper semicontinuous regularization. As a consequence of Choquet's Lemma it follows that $P_\theta[u]\in \PSH(X,\theta)$, see for instance \cite[Prop. 1.40]{GZ17}. Note that $P_\theta[V_\theta]=V_\theta$ as any element in the supremum is less than or equal to $V_\theta$. Functions $\phi \in \PSH(X,\theta)$ such that $\phi=P_\theta[\phi]$ are called \emph{model type envelopes} and they play the role of $V_\theta$ in the so-called prescribed singularities setting (for a reference see \cite{DDNL23}).
\begin{prop}\label{prop:ModelType}
    \begin{itemize}
        \item[i)] Let $u\in \PSH(X,\theta)$ such that $V_u=\int_X\theta^n_u>0$. Then $\phi:=P_\theta[u]\in \PSH(X,\theta)$ is a model type envelope.
        \item[ii)] Let $\phi\in \PSH(X,\theta)$ be a model type envelope and let $u\in \PSH(X,\theta)$ such that $u\preccurlyeq \phi$. Then $\sup_X u =\sup_X (u-\phi)$.
        In particular the partial order $\preccurlyeq$ coincides with $\leq$ on the set of model type envelopes.
    \end{itemize}
\end{prop}
\begin{proof}
    The first point is the content of \cite[Thm. 3.12]{DDNL17b}. The second point immediately follows from the definition of model type envelope since $\phi\leq 0$ and $u-\sup_X u\leq \phi$.  
\end{proof}
\noindent
Given $u\in \PSH(X,\theta)$ such that $V_u>0$, it then follows from \cite[Thm. 3.14]{DDNL17b} that $V_u=V_\phi$ where $\phi:=P_\theta[u]$ is the model type envelope associated, and vice versa if $\phi$ is a model type envelope less singular than $u$ such that $V_u=V_\phi>0$ then $\phi=P_\theta[u]$. However, as in the absolute setting (i.e. when $\phi=V_\theta$), $\phi$ may be strictly less singular than $u$. Functions $u\in \PSH(X,\theta)$ with positive Monge-Ampère mass such that $u-P_\theta[u]$ is bounded will be said to have $P_\theta[u]$\emph{-relative minimal singularities}.

\subsection{Complex Monge-Ampère equations with prescribed singularities.}\label{ssec:CMAPS}
One of the reasons to introduce the prescribed singularities setting is to solve complex Monge-Ampère equations with some given behaviour on the solutions (see the survey \cite{DDNL23}). Given a model type envelope $\phi$ of positive Monge-Ampère mass $V_\phi=\int_X \theta_\phi^n>0$ and given a non-pluripolar positive measure $\mu$ such that $\mu(X)=V_\phi$, the complex Monge-Ampère equation with prescribed singularities
\begin{equation}
    \label{eqn:MA_Prescr}
    \begin{cases}
        \theta_u^n=\mu\\
        u\in \PSH(X,\theta,\phi), \sup_X u=0
    \end{cases}
\end{equation}
admits a unique solution (see \cite[Thm. 4.28]{DDNL17b}, \cite[Thm. 4.7]{DDNL18b}), where we used the notation
$
\PSH(X,\theta,\phi):=\left\{u\in \PSH(X,\theta)\, : \, u\preccurlyeq \phi\right\}.
$
Extending the absolute case, if moreover $\mu$ has $L^p(\om^n)$-density then we have the following result.
\begin{thm}[{\cite[Thm. 4.1]{BEGZ10}, \cite[Thm. A]{DDNL18b}, \cite[Thm. 1.4]{DDNL17b}}]\label{thm:CMAeqnPS}
    Let $\phi\in \PSH(X,\theta)$ be a model type envelope such that $V_\phi>0$, let $\mu=f\omega^n$ where $0\leq f\in L^p(\omega^n)$ for some $p>1$ such that $\mu(X)=V_\phi$, and let $u\in\PSH(X,\theta,\phi)$ be the solution to \eqref{eqn:MA_Prescr}. Then
    $
    \phi-C\leq u\leq \phi
    $
    where the constant $C>0$ only depends on $p,\omega,\theta,\lVert f\rVert_{L^p(\omega^n)}$ and on a positive lower bound of $V_\phi$.
\end{thm}  

\noindent
As said in the Introduction, a key point in our approach is given by the following stability result for solutions of complex Monge-Ampère equations with prescribed singularities, which is a special case of \cite[Thm. 1.4]{DDNL19} (see also \cite[Thm. C]{Tru20b} for ordered families of prescribed singularities in the Kähler setting). In the absolute setting see also \cite{Kol03}, \cite[Thm. 1.1]{DZ10} and \cite[Thm. C]{GZ12}.
\begin{thm}[{\cite[Thm. 1.4]{DDNL19}}]
    \label{thm:Stability} Assume the following data.
    \begin{itemize}
        \item[i)] Let $\{\phi_k\}_k\subset \PSH(X,\theta)$ be a sequence of model type envelopes that converges to a model type envelope $\phi\in \PSH(X,\theta)$. Suppose that $\phi\geq \phi_k$, that $V_{\phi_k}>0$ for any $k\in \N$ and that
        \begin{equation}
            \label{eqn:Equivalent_Condition}
            \int_X \theta_{V_\theta}^j\wedge \theta_{\phi_k}^{n-j}\longrightarrow \int_X \theta_{V_\theta}^j\wedge \theta_\phi^{n-j}
        \end{equation}
        for any  $j=0,\dots,n-1$;
        \item[ii)] Let $f_j,f\geq 0$ such that $\lVert f\rVert_{L^p}, \lVert f_j\rVert_{L^p}\leq C$ uniformly for some $p>1$ and that $f_j\overset{L^1(\om^n)}{\longrightarrow} f$.
    \end{itemize}
    Let $u_k\in\PSH(X,\theta,\phi_k)$, $u\in\PSH(X,\theta,\phi)$, be respectively the unique solutions to
    $$
    \begin{cases}
        \theta_{u_k}^n=f_k\, \omega^n\\
        u_k\in \PSH(X,\theta,\phi_k), \, \sup_X u_k=0
     \end{cases} \quad \begin{cases}
        \theta_u^n=f\, \omega^n\\
        u\in \PSH(X,\theta,\phi), \, \sup_X u=0.
    \end{cases}
    $$
    Then $u_k\to u$ in $L^1$.
\end{thm}
\noindent
In \cite[Thm. 1.4]{DDNL19} the sequence of model type envelopes $\phi_k$ is supposed to converge to $\phi$ with respect to the so-called $d_S$\emph{-metric geometry}. However, since $\phi\geq \phi_k$ (which is the same as asking $\phi\succcurlyeq \phi_k$, see Proposition \ref{prop:ModelType}), this notion of convergence is equivalent to requiring \eqref{eqn:Equivalent_Condition} as proved in \cite[Lem. 3.6]{DDNL19}. Moreover, in \cite{DDNL19} the authors obtained the stronger outcome that $u_k\to u$ \emph{in capacity}, but we will only need the $L^1$-convergence in this paper.

\subsection{Functions with analytic singularities}
A function $u\in \PSH(X,\theta)$ is said to have \emph{analytic singularities (of type $(\mathcal{I},c)$)} for a coherent ideal $\mathcal{I}$ and a constant $c>0$ if locally
\begin{equation}
    \label{eqn:AnalSingularities_Local}
    u=_{\mathrm{loc}} h+ c\log\sum_{j}\lvert f_j \rvert^2
\end{equation}
where $h$ is a bounded function and $\{f_j\}_j$ are local generators of $\mathcal{I}$. We denote by $\mathcal{A}(X,\theta)$ the set of functions with analytic singularities. Letting $p:Y\to X$ be a log resolution of $\mathcal{I}$ such that $p^{-1}\mathcal{I}\cdot \mathcal{O}_Y=\mathcal{O}_Y(-D)$ for $D$ effective divisor, we have
\begin{equation}
    \label{eqn:Splitting}
    p^*\theta_u = S +c[D]
\end{equation}
for $S$ closed and positive current with \emph{bounded potentials}, i.e. $S=\tau+\ddc v$ for $\tau$ smooth closed $(1,1)$-form and $v\in \PSH(Y,\tau)\cap L^\infty(Y)$. Clearly \eqref{eqn:Splitting} is the Siu Decomposition of $p^*\theta_u$.

\begin{lem}\label{lem:ANSMS}
    Let $u\in \mathcal{A}(X,\theta)$ such that $V_u>0$, and let $\phi:=P_\theta[u]$. Then $u$ has $\phi$-relative minimal singularities.
\end{lem}
\begin{proof}
    As an immediate consequence of Proposition \ref{prop:ModelType} we have $u\leq \phi +\sup_X u$. 

    \noindent
    Next, let $\mathcal{I}$ be a coherent ideal sheaf and $c>0$ such that $u$ has analytic singularities of type $(\mathcal{I},c)$, and let $\pi:Y\to X$ be a log resolution such that $\pi^{-1}\mathcal{I}\cdot \mathcal{O}_Y=\mathcal{O}_Y(-D)$ for an effective divisor $D$. The Siu Decomposition of $\pi^*\theta_u$ is given as
    $
    \pi^*\theta_u = S +c[D],
    $
    where $S=\tau+\ddc \tilde{u}$ is a closed and positive current such that $\tilde{u}$ is a bounded $\tau$-psh function. As any $\pi^*\theta$-psh function is given by pullback of a $\theta$-psh function (see \cite[Prop. 1.2.7]{BouThesis}) and pulling-back clearly respects the partial order $\preccurlyeq$, we know that $\phi\circ\pi=P_{\pi^*\theta}[u\circ \pi]$. Therefore \cite[Lem. 5.1]{DDNL23} implies that
    $
    \pi^*\theta_\phi= T+c[D]
    $
    for a closed and positive current $T=\tau+\ddc \tilde{\phi}$. As $\tilde{u}$ is bounded, it follows that $\tilde{\phi}\preccurlyeq \tilde{u}$. Writing $c[D]=(\pi^*\theta-\tau)+\ddc v_D$, by construction we get
    $$
    \phi\circ \pi= \tilde{\phi}+v_D+C_1\preccurlyeq \tilde{u}+v_D=u\circ \pi +C_2
    $$
    for constants $C_1,C_2$.
    Hence $\phi\preccurlyeq u$, finishing the proof.
\end{proof}

\section{Analytic singularities associated with dominating K\"ahler classes}\label{sec:An_Sing}
\noindent
In this section, we introduce functions with \emph{K\"ahler analytic singularities}, which will be used as reference metrics in the sequel, and we prove a key Laplacian bound for such functions. 

\subsection{K\"ahler analytic singularities}\label{ssec:Functions_Dominating_Kahler}
Given a function $u\in\mathcal{A}(X,\theta)$ there may not exist a map $\pi:Y\to X$ such that the closed and positive current $S$ in \eqref{eqn:Splitting} is a K\"ahler form. Moreover, although $\{S\}$ is always nef, it is not necessarily K\"ahler. This motivates the following definition.

\begin{defi}\label{def:KANS}
    A function $u\in \PSH(X,\theta)$ is said to have \emph{Kähler analytic singularities} if there exists a modification $\pi:Y\to X$, where $Y$ is a compact K\"ahler manifold, such that
    \begin{equation*}
        \pi^*\theta_u=\omega_Y+c[D]
    \end{equation*}
    where $c>0$, $D$ is an effective divisor and $\omega_Y$ is a Kähler form on $Y$. We denote by $\mathcal{A}^K(X,\theta)$ the set of all $u\in \PSH(X,\theta)$ with Kähler analytic singularities.
\end{defi}
\noindent
By \cite[Lem. 2.11]{DRWNXZ23}, $\mathcal{A}^K(X,\theta)\subset \mathcal{A}(X,\theta)$, which justifies this notation.
\smallskip

\noindent
The next result summarizes some properties of $\mathcal{A}^K(X,\theta)$.
\begin{prop}\label{prop:PropOmegaK}
    \begin{itemize}
        \item[i)] $\mathcal{A}^K(X,\theta)\subset\mathcal{A}(X,\theta)$;
        \item[ii)] for any $u\in \mA^K(X,\theta)$ there exists $\varepsilon>0$ such that $u\in \PSH(X,\theta-\varepsilon\omega)$;
        \item[iii)] $\mA^K(X,\theta)$ is dense in $\PSH(X,\theta)$;
        \item[iv)] there exists $\psi\in \mA^K(X,\theta)$ such that
        $
        \mathrm{E}_+(\psi)=\mathrm{E}_{\mathrm{nK}}(\alpha).
        $
    \end{itemize}
\end{prop}
\begin{proof}
    The first point is the content of \cite[Lem. 2.11]{DRWNXZ23}, while $(ii)$ easily follows by taking the pushforward in $\pi^*\theta_u\geq \omega_Y\geq \varepsilon\pi^*\omega$.

    \noindent
    Let us now prove $(iv)$. By \cite[Thm. 3.17]{Bou04} there exists $v\in \mathcal{A}(X,\theta-\delta\omega)$, for $\delta>0$, such that $\mathrm{E}_+(v)=\mathrm{E}_{\mathrm{nK}}(\alpha)$. Note that $v$ can be taken to have \emph{gentle} analytic singularities (see \cite[Def. 2.6]{DRWNXZ23}) as observed in \cite[Lem. 2.9]{DRWNXZ23} and in the brief discussion immediately after. In particular we know that there exists  $\pi:Y\to X$ such that $\pi^*\theta_v=\eta+c[D]$ for a semipositive closed form $\eta$ and an effective divisor $D$.
    Resolving the indeterminacy locus of the bimeromorphic map $\pi^{-1}$ leads to a holomorphic map  $p:Z\to X$ given by a sequence of blow-ups of smooth centers such that
    $$
    \begin{tikzcd}
        Z \ar[dr, swap, "p"] \ar[rr, "q"] & & Y \ar[dl, "\pi"]\\
        & X &.
    \end{tikzcd}
    $$
    is a commutative diagram, where $q:Z\to Y$ is holomorphic. Note that $(v\circ \pi)_{|F} \equiv-\infty$ for any prime divisor $F$ in the support of $D$. Moreover, assuming without loss of generality that $\pi$ is a biholomorphism over $X\setminus\{v=-\infty\}$, we infer that $q(G)\subset \mathrm{Supp}(D)$ for any $q$-exceptional prime divisor $G$ and that $(v\circ p)_{|G}\equiv -\infty$ for any $p$-exceptional prime divisor $G$.

    \noindent
    Next, letting $E$ be a $p$-exceptional effective $\Q$-divisor such that $\{p^*\omega\}-\{E\}$ is a Kähler class, there exists $\varphi\in \PSH(X,\omega)$ such that $p^*\omega_\varphi= \omega_Z+[E] $ for a Kähler form $\omega_Z$ on $Z$, i.e. $\varphi\in \mA^K(X,\omega)$. We set $v_k:=v+\frac{c}{k}\varphi$. It is a $\theta$-psh function for any $k\geq \frac{c}{\delta}$ as
    $$
    \theta+\ddc v_k= \theta_v +\frac{c}{k}\ddc \varphi\geq \delta \omega+ \frac{c}{k}\ddc \varphi=\frac{c}{k}\omega_\varphi + \left(\delta-\frac{c}{k}\right)\omega,
    $$
    while pulling-back on $Z$ we have
    $$
    p^*\theta_{v_k}=p^*\theta_v +\frac{c}{k}\ddc (\varphi\circ p)=q^*\eta -\frac{c}{k}p^*\omega +\frac{c}{k}\omega_Z +c[q^*D]+\frac{c}{k}[E].
    $$
    As recalled in subsection \ref{ssec:Lelong_Siu}, it follows that $\pi^*\theta_v-\delta \pi^*\omega-c[D]\geq 0$, which gives $q^*\eta\geq \delta p^*\omega$. Hence $q^*\eta-\frac{c}{k}p^*\omega +\frac{c}{k}\omega_Z$ is Kähler for any $k\geq \frac{c}{\delta}$, i.e. $v_k\in \mA^K(X,\theta)$ for any $k\geq \frac{c}{\delta}$. Observe that since by construction $p(G)\subset \{v=-\infty\}=\mathrm{E}_{\mathrm{nK}}(\alpha)$ for any $G$ prime divisor in the support of $q^*D+E$, we deduce that $\mathrm{E}_{+}(v_k)=\mathrm{E}_{\mathrm{nK}}(\alpha)$ for any $k\geq \frac{c}{\delta}$. This concludes the proof of $(iv)$.

    \noindent
    It remains to prove $(iii)$. The computations just performed above show that any function $u\in\mathcal{A}(X,\theta-\varepsilon\om)$ with gentle analytic singularities can be weakly approximated by elements in $\mathcal{A}^K(X,\theta)$. Then, a renowned result of Demailly \cite{Dem92} (see also \cite[Thm. 3.2]{DP04}) shows that any function $u\in\PSH(X,\theta-\varepsilon\om)$ can be approximated by a sequence $u_k\in \mathcal{A}(X,\theta-\varepsilon_k\omega)$ for $\varepsilon_k>0$. Moreover, as observed in \cite{DRWNXZ23} the sequence $u_k$ can be taken to have gentle analytic singularities (see \cite[Thm. 2.8]{DRWNXZ23}). Thus, the weak closure of $\mathcal{A}^K(X,\theta)\subset \PSH(X,\theta)$ contains all the functions $u\in\PSH(X,\theta)$ such that $\theta_u\geq \varepsilon\om$ for some $\varepsilon>0$. But, letting $\varepsilon_0>0$ small enough and $\psi\in \PSH(X,\theta-\varepsilon_0\om)$, we observe that any function $u\in\PSH(X,\theta)$ can be weakly approximated by the sequence $u_k:=\left(1-\frac{1}{k}\right)u+\frac{1}{k}\psi\in \PSH\left(X,\theta-\frac{\varepsilon_0}{k}\omega\right)$. We deduce that $\mathcal{A}^K(X,\theta)$ is dense in $\PSH(X,\theta)$.
\end{proof}

\noindent
The following result characterizes the modifications $\pi$ appearing in Definition \ref{def:KANS}.
\begin{lem}\label{lem:Norm_Blowup}
    Let $\pi:Y\to X$ be a modification between compact K\"ahler manifolds such that $\beta+c\{D\}=\pi^*\alpha$ for $D$ effective divisor, $c\in \R_{>0}$ and $\beta$ K\"ahler class. Then
    \begin{itemize}
        \item[i)] $\pi$ is the normalized blow-up of the coherent ideal sheaf $\mathcal{I}_m:=\pi_*\mathcal{O}_Y(-mD)$ for every sufficiently divisible $m$;
        \item[ii)] for any K\"ahler form $\omega_Y\in \beta$ there exists $u\in \mathcal{A}^K(X,\theta)$ such that
        $
        \pi^*\theta_u =\omega_Y+c[D].
        $
        Moreover, $u$ has analytic singularities of type $\left(\mathcal{I}_m,c/m\right)$ for every sufficiently divisible $m\in\N$.
    \end{itemize}
\end{lem}
\begin{proof}
    For any $m\in\N$, $\mathcal{I}_m=\pi_*\mathcal{O}_Y(-mD)\subset \pi_*\mathcal{O}_Y=\mathcal{O}_X$, which is a coherent ideal sheaf by Grauert's Direct Image Theorem (\cite{Gr60}, see also \cite[Ch. XI,\, \S \hspace{0.005cm} 5]{DemNotes}). 
    As shown in the proof of \cite[Lem. 2.11]{DRWNXZ23} we know that for any $m\in\N$ divisible enough $\pi^{-1}\mathcal{I}_m\cdot \mathcal{O}_Y=\mathcal{O}_Y(-mD)$.
    Thus, by \cite[Lem. 8.2]{BouckNotes}, there is a commutative diagram
    \begin{equation}
        \label{eqn:Commutative}
        \begin{tikzcd}
            Y \ar[dr, swap, "\pi"] \ar[rr, "q_m"] & & Z_m \ar[dl, "p_m"]\\
            & X &
        \end{tikzcd}
    \end{equation}
    where $p_m:Z_m\to X$ is the normalized blow-up of $\mathcal{I}_m$ for $m$ divisible enough while $q_m$ is a holomorphic map. As $p_m^{-1}\mathcal{I}_m\cdot \mathcal{O}_{Z_m}=\mathcal{O}_{Z_m}(-D_m)$ for an effective divisor $D_m$, we deduce that $\mathcal{O}_Y(-mD)\simeq q_m^*\mathcal{O}_{Z_m}(-D_m)$ as line bundles on $Y$.

    \noindent
    It remains to prove that $q_m$ is a biholomorphism. Since $Z_m$ is normal, by the analytic Zariski Main Theorem it is enough to show that $q_m$ has zero dimensional fibers. As $\pi$ is locally projective by \cite[Prop. 3.3.1]{Nak02} (it is actually projective by \cite[Cor. 4.2]{BH24}), assume by contradiction that there exists an irreducible curve $C\subset Y$ such that $q_m(C)$ is a point. By the Projection Formula, it follows that
    $$
    0<\beta\cdot C=\pi^*\alpha\cdot C -cD\cdot C  = q_m^*\left(p_m^*\alpha-\frac{c}{m} D_m\right)\cdot C=0,
    $$
    which is clearly a contradiction. This concludes the proof of $(i)$.

    \noindent
    Fix now $\omega_Y\in \beta$ K\"ahler form. As the fibers of $\pi:Y\to X$ are connected, there exists a unique closed and positive current $T\in \alpha$ such that $\pi^*T=\omega_Y+c[D]$. Following again the proof of \cite[Lem. 2.11]{DRWNXZ23}, we obtain that $T=\theta_u$ for $u\in\mathcal{A}^K(X,\theta)$ of analytic singularities of type $\left(\mathcal{I}_m, c/m\right)$ for any $m\in \N$ divisible enough. 
\end{proof}

\subsection{Laplacian bounds in $\mA^K(X,\theta)$.}
Here we prove a useful Laplacian bound for elements in $\mA^K(X,\theta)$. 

\begin{prop}\label{prop:Bound_Lap}
    Let $v\in \mA^K(X,\theta)$ with analytic singularities of type $(\mathcal{I},c)$. Then there exist constants $A>0,C>0$ such that 
    $
        -C\leq \Delta_\omega v \leq C e^{-Av}
    $
    on $X\setminus V(\mathcal{I})$.
\end{prop}
\begin{proof}
    Let $\pi:Y\to X$ be a modification between compact K\"ahler manifolds such that $\pi^*\theta_v=\omega_Y+c[D]$ for a Kähler form $\omega_Y$ and an effective divisor $D$.
    We have $\pi^*\omega^n=e^{\phi_{Y/X}+g}\omega_Y^n$, where $g\in C^\infty(Y)$ while $\phi_{Y/X}$ is a q-psh function associated with the effective divisor $K_{Y/X}$, i.e. there exists $\tau$ smooth closed $(1,1)$-form such that $\tau+\ddc \phi_{Y/X}=[K_{Y/X}]$. As $\pi^*\omega$ is a smooth Kähler form on $Y\setminus \Exc(\pi)$, from \cite[Lem. 14.4]{GZ17} it follows that
    \begin{equation}
        \label{eqn:Combining1}
        \tr_{\pi^*\omega}\omega_Y\leq \frac{\omega_Y^n}{\pi^*\omega^n}\left(\tr_{\omega_Y}\pi^*\omega\right)^{n-1}\leq C_2 e^{-\phi_{Y/X}}
    \end{equation}
    over $Y\setminus \Exc(\pi)$ for a constant $C_2>0$.
    Next, $
    \phi_{Y/X}=\sum_{j}b_j \log\lvert s_j\rvert_{h_j}^2
    $
    where $K_{Y/X}=\sum_j b_j E_j$ for $b_j\in \N$, $h_j$ are smooth hermitian metrics on $\mathcal{O}_Y(E_j)\to Y$ and $s_j$ are holomorphic sections on $\mathcal{O}_Y(E_j)\to Y$ cutting out the exceptional prime divisors $E_j$, i.e. $\{s_j=0\}=E_j$.
    Since by Lemma \ref{lem:Norm_Blowup}, $\pi$ is the normalized blowup along the ideal $\mathcal{I}_m:=\pi_*\mathcal{O}_Y(-mD)$ for some sufficiently divisible $m$ and $v$ has analytic singularities of type $\left(\mathcal{I}_m,c/m\right)$, we infer that $\pi$ is a biholomorphism over $X\setminus V(\mathcal{I}_m)=X\setminus V(\mathcal{I})$. In particular, $\pi\left(E_j\right)\subset V(\mathcal{I})$ and $\ord_{E_j} D>0$ for any $j$. Note also that, without loss of generality, we can assume that $\pi$ is not a biholomorphism, since otherwise the desired inequalities are trivial. Thus, writing the exceptional part of $D$ as $\sum_j a_j E_j$ where $a_j\in \Z_{>0}$, by construction we have $\nu(v\circ \pi, E_j)=c\,a_j$ for any $j$, from which it follows that
    \begin{equation}
        \label{eqn:Combining2}
        \frac{C_3}{c}\, v\circ \pi\preccurlyeq \phi_{Y/X},
    \end{equation}
    where $C_3:=\max_j \frac{b_j}{a_j} \in \Q_{>0}$.
    Therefore, on $ Y\setminus \mathrm{Supp}(D) \subset Y\setminus \Exc(\pi) $ we deduce that
    $$
    \pi^*\theta_v=\omega_Y\leq C_2 e^{-\phi_{Y/X}}\pi^*\omega\leq C_4 e^{-\frac{C_3}{c}v\circ \pi}\pi^*\omega
    $$
    for a constant $C_4>0$, combining \eqref{eqn:Combining1} and \eqref{eqn:Combining2}. Hence, setting $A:=\frac{C_3}{c}$, on $X\setminus V(\mathcal{I})\simeq Y\setminus \mathrm{Supp}(D) $ we obtain
    $$
    -C\leq \tr_{\om}(\theta_v)-\tr_{\om}\theta=\Delta_\omega v\leq C_5 e^{-Av}-\tr_\omega \theta\leq C e^{-Av}
    $$
    for a suitable $C>0$ since $v$ is bounded from above and $\theta $ is smooth. This concludes the proof.
\end{proof}

\section{Regularity in the prescribed singularities setting}\label{ssec:Reg_PreSing}
\noindent
In this subsection, we want to establish some Laplacian estimates with \emph{uniform growth} for complex Monge-Ampère equations with certain analytic prescribed singularities that dominate (the singularities defined by) a fixed function with K\"ahler analytic singularities and whose geometry is, in some sense, under control.
More precisely, 
\begin{itemize}
    \item[i)] we assume there exists $\psi\in \mA^K(X,\theta)$ such that $\theta_\psi=\om'+[F]$ for $\om'$ K\"ahler form and $F$ effective $\R$-divisor;
    \item[ii)] we fix $\varphi\in\mA(X,\theta-\varepsilon \om)$ for $\varepsilon>0$, assume that $\varphi\succcurlyeq  a\psi$ for a constant $a>0$ and we denote by $\pi:Y\to X$ the normalized blowup of the associated ideal sheaf; 
    \item[iii)] we assume there exists a constant $b>0$ such that $[K_{Y/X}]\leq  b[\pi^*F]$ as Weil divisors.
\end{itemize}
Note that the function $\psi$ is not necessarily assumed to be smooth on the ample locus of $\alpha$.
\smallskip

\noindent
We start by observing that the singularities of $\varphi$ are associated to a K\"ahler class on the normal K\"ahler space $Y$.
\begin{lem}\label{lem:Change_Funct}
There exists $\varphi'\in \PSH(X,\theta)$ such that $\lvert\varphi-\varphi' \rvert\leq C$ and such that
$
\pi^{*}\theta_{\varphi'}=\omega_Y + [E]
$
for a K\"ahler form $\om_Y$ on $Y$ and an effective divisor $E$.
\end{lem}
\begin{proof}
    Let $\mathcal{I}$ and $c$ be, respectively, the coherent ideal sheaf and the positive constant such that $\varphi$ has analytic singularities of type $\left(\mathcal{I},c\right)$. By hypothesis we then have
    $
    \pi^*\theta_{\varphi}=S_Y +[E]
    $
    for a closed and positive current $S_Y$ with bounded potentials such that $\gamma:=\{S_Y-\varepsilon \pi^*\om\}$ is nef. Moreover, $\{S_Y\}=\{\pi^*\theta\}-\{E\}$ is $\pi$-relatively K\"ahler since $\pi$ is the normalized blowup of $\mathcal{I}$  (cf. \cite[Lem. 8.2]{BouckNotes}). Thus, there exists $A>0$ such that $\kappa:=\{S_Y+A\pi^*\om\}$ is K\"ahler. For $0<t\leq \frac{\varepsilon}{\varepsilon+A}$ we can then write
    $$
    \{S_Y\}=(1-t)\gamma+ t\kappa +(\varepsilon-t\varepsilon-tA)\{\pi^*\om\},
    $$
    i.e. $\{S_Y\}$ is sum of two nef classes and a K\"ahler class. Hence $\{S_Y\}=\{\om_Y\}$ for $\om_Y$ K\"ahler form. Since the fibers of $\pi$ are connected, there exists $\varphi'\in\PSH(X,\theta)$ such that $\pi^*\theta_{\varphi'}=\omega_Y+[E]$ (cf. \cite[Prop. 1.2.7]{BouThesis}). Finally, since by construction $S_Y=\omega_Y+\ddc v$ for $v$ with bounded potentials, proceeding as in Lemma \ref{lem:ANSMS} it can be easily checked that $\varphi-\varphi'$ is globally bounded.
\end{proof}
\begin{thm}
    \label{thm:Lap_PreSingb_New}
    Let $\psi, \varphi$ and $b$ as in the setting above, and let $u\in \PSH(X,\theta)$ be a solution to the complex Monge-Ampère equation with prescribed singularities
        \begin{equation}\label{eqn:MAeqnPS}
            \begin{cases}
            \theta_u^n = e^{\phi}\,\omega^n,\\
            u\in\PSH\left(X,\theta, P_\theta[\varphi]\right), \sup_X u=0,\\
            \lvert u-\varphi\lvert \leq C.
            \end{cases}
        \end{equation}
    where $\phi$ is a smooth function such that $\int_X e^{\phi}\om^n=\int_X \theta_{\varphi}^n$. Then there exists a positive constant $C_1$ such that
    \begin{equation}
        \label{eqn:Lap_PreSingb_New}
        \theta_u \leq C_1\, e^{-b(n-1)\psi}\, \theta_\psi
    \end{equation}
    on $X\setminus \{\psi=-\infty\}$. In particular, $\theta_u$ is K\"ahler over $X\setminus \{\psi=-\infty\}$.
\end{thm}
\noindent
As $\varphi$ has relative minimal singularities (Lemma \ref{lem:ANSMS}), $\int_X \theta_{P_\theta[\varphi]}^n=\int_X \theta_{\varphi}^n\geq \varepsilon^n\int_X \om^n>0 $ where $P_\theta[\varphi]$ is a model type envelope (see Proposition \ref{prop:ModelType}). Thus, the existence of a solution of the complex Monge-Ampère equation \eqref{eqn:MAeqnPS} is given by Theorem \ref{thm:CMAeqnPS}.
\begin{proof}
    Set $\Omega:=X\setminus\{\psi=-\infty\}$. Thanks to Lemma \ref{lem:Change_Funct} and by what recalled in subsection \ref{ssec:Lelong_Siu}, pulling back to $Y$ we have $\pi^*\theta_u=\omega_{Y,\tilde{u}}+[E]$ for $\tilde{u}\in\PSH(Y,\omega_Y)$ where $\om_Y$ is a K\"ahler form. As the non-pluripolar product does not charge pluripolar sets,
    $
    \omega_{Y,\tilde{u}}^n=e^{\phi\circ \pi-g}\omega_Y^n
    $
    for a function $g\in C^{\infty}\left(Y\setminus \Exc(\pi)\right)$. Set $v:=\phi\circ \pi+b\psi\circ \pi, w:=g+b\psi\circ \pi$, so that
    $$
    e^{\phi\circ \pi-g}=e^{v-w}.
    $$
    We want to apply Theorem \ref{thm:Y} of the next subsection, so we need to check that all the hypotheses are satisfied. Clearly $v\in \PSH(Y,C_2\om_Y)\cap C^\infty\left(Y\setminus \mathrm{Supp}(\pi^*F)\right)$ for $C_2>0$ large, while the inequality $C_3\om_Y^n\geq \pi^*\om^n=e^{v-w-\phi\circ \pi}\om_Y^n$ gives $v-w$ bounded from above, i.e. $e^{v-w}\in L^p(\om_Y^n)$ for any $p>1$. Since $\varphi\succcurlyeq a\psi$ for $a>0$, we also have that $Y^{\reg}\supset Y\setminus \Exc(\pi)\supset Y\setminus \mathrm{Supp}(\pi^*F)$. Thus, working on a suitable resolution $p:W\to Y$ with the associated complex Monge-Ampère equation on $W$, we infer that $\om_{Y,\tilde{u}}\leq C_K \om_Y$ on any compact set $K\Subset Y\setminus \mathrm{Supp}(\pi^*F)$ and that $\tilde{u}\in L^\infty(Y)$ (cf. \cite[Sec. 5, Thm. B]{BEGZ10}). By standard Evans-Krylov theory and Schauder estimates (see \cite[Sec. 14.3]{GZ17}), this leads to $\tilde{u}\in C^{\infty}\left(Y\setminus \mathrm{Supp}(\pi^*F)\right)\cap L^\infty(Y)$. By hypothesis we also have
    \begin{multline*}
        \Ric(\om_{Y,\tilde{u}})=-\ddc \phi\circ \pi-\ddc \log (\pi^*\om^n)=-\ddc \phi\circ \pi+\pi^*\Ric(\om)-[K_{Y/X}]\\
        \geq -\ddc \phi\circ \pi+\pi^*\Ric(\om)-b[\pi^*F]\geq -C_4\om_Y-\ddc v 
    \end{multline*}
    on $Y^\reg$, where the second equality follows from a local calculation. Similarly,
    \begin{multline*}
        \ddc w=\ddc (g+b\psi\circ \pi)=\pi^*\Ric(\om)-[K_{Y/X}]-\Ric(\om_Y)+b\ddc \psi\circ \pi\\
        \geq \pi^*\Ric(\om)-b(\pi^*\theta-\pi^*\om')-\Ric(\om_Y)\geq -C_5\om_Y,
    \end{multline*}
    on $Y^\reg$, where in the last inequality we used that $\Ric(\om_Y)\leq C_6\om_Y$ for $C_6$ large. As $Y$ is normal, the inequality of currents $C_5\om_Y +\ddc w\geq 0$ on $Y^\reg$ extends to the whole $Y$. In particular, $w$ is q-psh and $v-w$ is in $L^1(\om_Y)$. This concludes the check of all the hypotheses in Theorem \ref{thm:Y}.
    
    \noindent
    Applying Theorem \ref{thm:Y}, we get
    $
    \om_{Y,\tilde{u}}\geq B_1e^{b\psi\circ \pi}\om_Y
    $
    for a constant $B_1$, which leads to 
    $$
    \pi^*\theta_u=\om_{Y,\tilde{u}}\geq B_1e^{b\psi\circ \pi}\om_Y\geq B_2 e^{b\psi\circ \pi}\pi^*\om'= B_2e^{b\psi\circ \pi} \pi^*\theta_\psi
    $$ 
    over
    $\pi^{-1}\Omega=Y\setminus \mathrm{Supp}(\pi^*F)\subset  Y\setminus \Exc(\pi)$, for a constant $B_2>0$. Thus, letting $\delta>0$ so that $\omega'\geq \delta \omega$, \cite[Lem. 14.4]{GZ17} yields
    $$
    \tr_{\theta_\psi}\theta_u\leq \frac{\theta_u^n}{\theta_\psi^n}\left(\tr_{\theta_u}\theta_\psi\right)^{n-1}\leq \delta^{-n}e^{\phi}B_2^{-n+1}e^{-b(n-1)\psi}\leq B_3 e^{-b(n-1)\psi}
    $$
    over $\Omega$, for a constant $B_3$, where $\delta>0$ is such that $\om'\geq \delta \om$. This concludes the proof of \eqref{eqn:Lap_PreSingb_New}, and gives that $\theta_u$ is K\"ahler on $\Om$.
\end{proof}

\subsection{An extension of \cite[Thm. 1.2]{CCHSTT25}.}
The goal of this subsection is to establish the following result.
\begin{thm}\label{thm:Y}
    Let $(X,\om_X)$ be a compact normal K\"ahler space endowed with a smooth K\"ahler metric $\om_X$\footnote{We refer to \cite{Demailly_1985} for the pluripotential theory on singular K\"ahler spaces.}. 
    Suppose that $u\in \PSH(X,\om_X)\cap L^\infty(X)$ is such that $ \om_{X,u}^n =e^{-w+v}\om_X^n$ where
    \begin{itemize}
        \item[i)] $u$ is smooth on $X\setminus \mathrm{Supp}(D)$ for a divisor $D$ whose support contains $X^{\sing}$;
        \item[ii)] $v\in \PSH(X,C_1\om_X)$, $v-w\in L^1(\om_X)$ and $e^{v-w}\in L^p(\om_X)$ for some $p>1$; 
        \item[iii)] $v\in C^\infty(X\setminus\{v=-\infty\})$ where $X^{\sing}\subset \{v=-\infty\}\subset \mathrm{Supp}(D)$ if $\{v=-\infty\}$ is not empty;
        \item[iv)] $\Ric(\om_{X,u})\geq -A(\om_{X,u}+\om_X)-\ddc v$ on $X^{\reg}$ for some $A>0$.
    \end{itemize}
    Then there exists a constant $C_2>0$ such that $\om_{X,u}\geq C_2e^{v} \om_X$.
\end{thm}
\noindent
Theorem \ref{thm:Y} extends \cite[Thm. 1.2]{CCHSTT25}, which corresponds to the case $v$ constant.
Similarly to \cite{CCHSTT25}, to prove Theorem \ref{thm:Y}, we start by showing the existence of a \emph{good} approximation of $\om_{X,u}$.
\begin{prop}\label{prop:Tame}
    Suppose that $\om_{X,u}$ is as in the statement of Theorem \ref{thm:Y}. Then it admits a \emph{tame approximation} by metrics $\om_{\varepsilon}$ on a resolution of singularities $\pi:Y\to X$, such that
    \begin{equation}
        \label{eqn:Ricci_Tame}
        \lVert \left(\Ric(\om_\varepsilon)+\ddc v_\varepsilon+2A(\om_\varepsilon+\pi^*\om_X) \right)_- \rVert_{L^1(\om_\varepsilon)}\longrightarrow 0
    \end{equation}
    as $\varepsilon\to 0$. Here $\{v_\varepsilon\}_{\varepsilon>0}$ is a suitable smooth approximation of $v\circ \pi$.
\end{prop}
Following \cite[Def. 2]{Sze25}, \cite[Def. 1.4]{CCHSTT25}, by tame approximation we mean the following:
\begin{itemize}
    \item[i)] $\pi:Y\to X$ is a biholomorphism over $X\setminus \mathrm{Supp}(D)$;
    \item[ii)] $\om_\varepsilon$ are K\"ahler forms on $Y$ such that $\om_\varepsilon\to \pi^*\om_{X,u}$ as $\varepsilon\to 0$, smoothly on $\pi^{-1}\left(X\setminus \mathrm{Supp}(D)\right)$;
    \item[iii)] Writing $\om_\varepsilon:=\pi^*\om_X+\varepsilon\om_Y+\ddc u_\varepsilon$, where $\om_Y$ is a K\"ahler form on $Y$, we have
    $$
    \sup_Y \lvert u_\varepsilon \rvert\leq C, \quad \int_Y \left( \frac{\om_\varepsilon^n}{\om_Y^n}\right)^p \om_Y^n\leq C
    $$
    for constants $C>0, p>1$, independent of $\varepsilon$.
\end{itemize}
\begin{proof}
    We adapt the proof of \cite[Prop. 3.1]{CCHSTT25}.

    \noindent Let $\pi:Y\to X$ be a resolution of singularities (cf. \cite[Lem. 2.2]{CMM17}) that is a biholomorphism over $X^\reg\supset X\setminus\mathrm{Supp}(D)$, and let $\om_Y$ be a K\"ahler form on $Y$. On $Y\setminus \Exc(\pi)$, we identify $\om_X$ with $\pi^*\om_X$ and similarly for $\om:=\om_{X,u}$, by an abuse of notations. By the Ricci bound on $\Ric(\om)$ and the Monge-Ampère equation we get
    \begin{equation}\label{eqn:Y1}
        \Ric(\om_X)+\ddc w\geq -A(\om+\om_X)
    \end{equation}
    on $Y\setminus \Exc(\pi)$, which is \cite[eqn. (3.1)]{CCHSTT25} where $-F$ is replaced by $w$. Working locally, it follows from \eqref{eqn:Y1} that $w$ is bounded from above. Without loss of generality we can also suppose that $\pi^*\om_X^n=e^g\om_Y^n$ for $g=\sum_i a_i \log\lvert s_i \rvert_{h_i}^2$ where $h_i$ are hermitian metrics, with curvature $\Theta_{h_i}$, on the line bundles $\mathcal{O}_{Y}(E_i)$ for $\pi$-exceptional prime divisor $E_i$, $s_i$ are holomorphic sections such that $\{s_i=0\}=E_i$ while $a_i>0$. The choice of the metrics $h_i$ is then made to satisfy $\Ric(\om_X)=\Ric(\om_Y)+\sum_ia_i \Theta_{h_i}$ on $Y\setminus \Exc(\pi)$. From \eqref{eqn:Y1} we get
    $$
    \ddc (w+Au)+\Ric(\om_Y)+\sum_{i}a_i \Theta_{h_i}\geq -2A\om_X
    $$
    on $Y\setminus \Exc(\pi)$, which corresponds to \cite[eqn. (3.3)]{CCHSTT25} for $-F$ replaced by $w$. Such inequality among currents extends to $Y$ as $w,Au$ are bounded from above. Setting $G:=Au+w$, we then define $u_\varepsilon\in \PSH(Y,\pi^*\om_X+\varepsilon\om_Y)$ as the solution to
    $$
    \begin{cases}
        (\pi^*\om_X+\varepsilon \om_Y+\ddc u_\varepsilon)^n=e^{A u_\varepsilon-G_\varepsilon+g_\varepsilon+v_\varepsilon}\om_Y^n,\\
        u_\varepsilon\in \PSH(Y,\pi^*\om_X+\varepsilon\om_Y),
    \end{cases}
    $$
    where $\{G_\varepsilon,g_\varepsilon\}_{\varepsilon>0}$ are respectively smoothing of $\max\{G,-\varepsilon^{-1}\},\max\{g,-\varepsilon^{-1}\}$ constructed as in \cite[Prop. 3.1]{CCHSTT25}, while $\{v_{\varepsilon}\}_{\varepsilon>0}$ is given as $v_\varepsilon:=w_\varepsilon\circ \pi$ where $\{w_\varepsilon\}_{\varepsilon>0}$ is a smoothing of $\max\{v,-\varepsilon^{-1}\}$. Note that, in the non-trivial case where $\{v=-\infty\}$ is not empty, we can obtain $w_\varepsilon\in \PSH(X,C_1\om_X)\cap C^\infty(X)$ by a regularized maximum procedure as $\{v=-\infty\}\supset X^{\sing}$. Thus $v_\varepsilon\searrow v\circ \pi$ as $\varepsilon\to 0$, locally smoothly on $\pi^{-1}\left(X\setminus \mathrm{Supp}(D)\right)$, and we can assume $v_\varepsilon\leq\max\{v\circ \pi,-\varepsilon^{-1}\}+1$. Similarly, we know that $G_\varepsilon\searrow G$, locally smoothly on $\pi^{-1}\left(X\setminus \mathrm{Supp}(D)\right)$, and that $\max\{G,-\varepsilon^{-1}\}\leq G_\varepsilon\leq \max\{G,-\varepsilon^{-1}\}+1$ (and similarly for $g_\varepsilon$).
    Moreover, since
    $$
    v_\varepsilon+g_\varepsilon\leq \max\{g,-\varepsilon^{-1}\}+\max\{v\circ \pi,-\varepsilon^{-1}\}+2\leq \max\{g+v\circ \pi, -\varepsilon^{-1}\}+2+\max\{\sup_Y g,0\} +\max\{\sup_X v,0\},
    $$
    it follows that
    \begin{align*}
         \int_Ye^{p(-G_\varepsilon+g_\varepsilon+v_\varepsilon)}\om_Y^n\leq& C_3\int_Y e^{p\left(-\max\{G,-\varepsilon^{-1}\}+\max\{g+v\circ \pi,-\varepsilon^{-1}\}\right)}\om_Y^n\\
         \leq &C_3\int_Y e^{p\max\{g+v\circ \pi-G,0\}}\om_Y^n\leq C_3\int_Y e^{p(g+v-G)}\om_Y^n+ C_3\int_Y\om_Y^n\\
         \leq & C_4\left(1+\int_X e^{p(v-w)}\om_X^n\right)\leq C_5
     \end{align*}
    where in the second-to-last inequality we used the boundedness of $u$, while the last follows from the fact the hypothesis $e^{v-w}\in L^p(\om_X^n)$. We can then proceed in the same way as in \cite[Prop. 3.1]{CCHSTT25}, essentially replacing $g_\varepsilon$ by $g_\varepsilon+v_\varepsilon$ in their calculations, to obtain $\lvert u_\varepsilon \rvert\leq C_6$ uniformly and $u_\varepsilon\to u\circ \pi$ weakly on $Y$ and locally smoothly over $\pi^{-1}\left(X\setminus\mathrm{Supp}(D)\right)$. Therefore, $\om_\varepsilon$ is a tame approximation of $\om$ and it remains to check \eqref{eqn:Ricci_Tame}.

    \noindent
    By construction, we have
    \begin{equation}\label{eqn:Y2}
        \Ric(\om_\varepsilon)\geq -A\om_\varepsilon-2A\om_X-\ddc v_\varepsilon+\alpha_\varepsilon-\beta_\varepsilon
    \end{equation}
    for $\alpha_\varepsilon:=\ddc G_\varepsilon+\Ric(\om_Y)+\sum_i a_i\Theta_{h_i}+3A\om_X, \beta_\varepsilon:=\ddc g_\varepsilon+\sum_i a_i \Theta_{h_i}$. Thus, the same calculation performed in the last part of the proof of \cite[Prop. 3.1]{CCHSTT25} gives
    $$
    \lim_{\varepsilon\to 0}\int_Y \left(\lvert \alpha_{\varepsilon,-} \rvert_{\om_\varepsilon}+\lvert \beta_{\varepsilon,+} \rvert_{\om_\varepsilon}\right)\om_{\varepsilon}^n=0.
    $$
    Hence, since by \eqref{eqn:Y2} $\Ric(\om_\varepsilon)+\ddc v_\varepsilon+2A(\om_\varepsilon+\om_X)\geq \alpha_\varepsilon-\beta_\varepsilon$, we deduce \eqref{eqn:Ricci_Tame}, concluding the proof. 
\end{proof}
We can now prove Theorem \ref{thm:Y}.
\begin{proof}[Proof of Theorem \ref{thm:Y}.]
    We follow the strategy of the proof of \cite[Thm. 3.2]{CCHSTT25}, which in turn is strongly inspired by \cite[Thm. 16]{Sze25}. 

    \noindent
    Let $\Omega:=Y\setminus \left(\Exc(\pi)\cup \pi^{-1}\mathrm{Supp}(D)\right)$, and set $\om:=\pi^*\om_X$. As $\om,\om_\varepsilon$ are K\"ahler forms on $\Om$, an application of Chern-Lu inequality to the map $(\Om,\om_\varepsilon)\to \left(\pi(\Om),\om_X\right)$ gives 
    \begin{equation}
        \label{eqn:Mah1}
        \Delta_{\om_\varepsilon}\left(\log \tr_{\om_\varepsilon}\om\right)\geq \frac{\langle \Ric(\om_\varepsilon),\om\rangle_{\om_\varepsilon}}{\tr_{\om_\varepsilon}\om}-C_3\tr_{\om_\varepsilon}\om
    \end{equation}
    on $\Omega$. We clearly have
    \begin{equation}\label{eqn:Mah2}
        \Ric(\om_\varepsilon)\geq \left(\Ric(\om_\varepsilon)+\ddc v_\varepsilon+2A(\om_\varepsilon+\om)\right)_--2A(\om_\varepsilon+\om)-(C_1\om+\ddc v_\varepsilon),
    \end{equation}
    where we used that $v_\varepsilon\in \PSH(Y,C_1\om)$ (see the construction of $v_\varepsilon$ given in the proof of Proposition \ref{prop:Tame}).
    Thus, using that for any two $(1,1)$-forms $\alpha\geq 0,\beta\geq 0$ we have $\langle \alpha,\beta \rangle_{\om}\leq \tr_\om \alpha \tr_\om \beta$, plugging \eqref{eqn:Mah2} in \eqref{eqn:Mah1} yields
    \begin{multline*}
        \Delta_{\om_\varepsilon}\left(\log \tr_{\om_\varepsilon}\om+ v_\varepsilon\right)
        \geq -\lvert \left(\Ric(\om_\varepsilon)+\ddc v_\varepsilon+2A(\om_\varepsilon+\om)\right)_-\rvert_{\om_\varepsilon}
        -2An-(2A+C_1+C_3)\tr_{\om_\varepsilon}\om
    \end{multline*}
    As $\Delta_{\om_\varepsilon}(-u_\varepsilon)\geq \tr_{\om_\varepsilon}\om-n$, we collect
    \begin{multline*}
        \Delta_{\om_\varepsilon}\left(\log \tr_{\om_\varepsilon}\om+ v_\varepsilon-(2A+C_1+C_3)u_\varepsilon\right)\\
        \geq -\lvert \left(\Ric(\om_\varepsilon)+\ddc v_\varepsilon+2A(\om_\varepsilon+\om)\right)_-\rvert_{\om_\varepsilon}-(4A+C_1+C_3)n.
    \end{multline*}
    on $\Omega$.
    Next, set $\Phi_\varepsilon:=\max\left\{0,\log \tr_{\om_\varepsilon}\om+ v_\varepsilon-(2A+C_1+C_3)u_\varepsilon\right\}$ and observe that $\Phi_\varepsilon$ is bounded for any $\varepsilon>0$ fixed. In particular,
    $$
    \Delta_{\om_\varepsilon}\Phi_\varepsilon\geq- \lvert \left(\Ric(\om_\varepsilon)+\ddc v_\varepsilon+2A(\om_\varepsilon+\om)\right)_-\rvert_{\om_\varepsilon}-(4A+C_1+C_3)n.
    $$
    on $Y$ in a distributional sense.
    Thus, exploiting the properties of the Heat kernel $H_\varepsilon$ on $(Y,\om_\varepsilon)$ described in \cite[Thm. 2.2]{CCHSTT25}, we can proceed as in \cite[Thm. 3.2]{CCHSTT25} to obtain
    $$
    \partial_t \int_Y \Phi_\varepsilon(y)H_\varepsilon(x,y,t)\om_\varepsilon^n(y)\geq -2(4A+C_1+C_3)n
    $$
    for every $t\in(0,1]$ and every sufficiently small $\varepsilon>0$ (depending on $t$). From this we deduce
    \begin{multline}
        \label{eqn:Heat}
        \int_Y \Phi_\varepsilon(y)H_\varepsilon(x,y,t_0)\om_{\varepsilon}^n(y)\leq 2(4A+C_1+C_3)n + \int_Y \Phi_\varepsilon(y)H_\varepsilon(x,y,1)\om_{\varepsilon}^n(y)\\
        \leq 2(4A+C_1+C_3)n+D  \int_Y \left(\tr_{\om_\varepsilon}\om\right) e^{v_\varepsilon-(2A+C_1+C_3)u_\varepsilon}\om_{\varepsilon}^n, 
    \end{multline}
    where the last inequality follows from $H_\varepsilon(x,y,1)\leq D$ and $\max\{\log f,0\}\leq f$ if $f$ is positive. Since $v_\varepsilon\leq \max\{\sup_X v\circ \pi,0\}+1$ and $u_\varepsilon\geq -C_4$ uniformly in $\varepsilon>0$ (cf. the proof of Proposition \ref{prop:Tame}), from \eqref{eqn:Heat} we deduce
    $$
    \int_Y \Phi_\varepsilon(y)H_\varepsilon(x,y,t_0)\om_\varepsilon^n(y)\leq C_4
    $$
    for a constant $C_4$ independent of $\varepsilon, t_0$. As $v_\varepsilon\geq v$,
    setting $\tilde{\Phi}_\varepsilon:=\max\{0,\log \tr_{\om_\varepsilon}\om +v-(2A+C_1+C_3)u_\varepsilon\}$, it follows that
    \begin{equation}
        \label{eqn:Heat2}
        \int_Y \tilde{\Phi}_\varepsilon(y)H_\varepsilon(x,y,t_0)\om_{\varepsilon}^n(y)\leq C_5.
    \end{equation}
    Thus, as $u_\varepsilon$ is uniformly bounded and $\om_{\varepsilon}\to \pi^*\om_{X,u}$ locally smoothly on $\Omega$, letting first $\varepsilon\to 0$ and then $t_0\to 0$ in \eqref{eqn:Heat2}, we get
    $
    e^v\tr_{\om_{X,u}}\om_X\leq C_6
    $
    for a constant $C_6$ depending only on $C_5$ and on the bound $\lvert u_\varepsilon\rvert\leq C_4$. Hence $\om_{X,u}\geq C_6^{-1}e^v\om_X$, concluding the proof.  
\end{proof}
\begin{rmk}
    A closer look at the proof of Theorem \ref{thm:Y} shows that the constant $C_2$ only depends on $C_1$, on $A$, on the choice of the resolution of singularities $\pi:Y\to X$, on the cohomology classes $\{\om_\varepsilon\}$, on the K\"ahler form $\omega_X$, on the $\sup_X v$ and on the constant uniform bound on $\lVert u_\varepsilon\rVert_{L^\infty}$.
\end{rmk}

\section{Regularity of solutions to complex Monge-Ampère equations}\label{sec:Main}
\noindent
In this section we prove our main result.
\begin{thm}\label{thm:MT}
    Let $\alpha=\{\theta\}$ be a big class, let $\psi_{nK}\in\mA^K(X,\theta), \sup_X \psi_{nK}=0$ such that $\mathrm{E}_+(\psi_{nK})=\mathrm{E}_{\mathrm{nK}}(\alpha)$ and let $\pi:Z\to X$ be a modification between compact K\"ahler manifolds such that $\pi^*\theta_{\psi_{nK}}=\omega_Z+c[E]$ for a Kähler form $\omega_Z$, $c>0$ and an effective divisor $E$. 
    Consider the complex Monge-Ampère equation
    \begin{equation}
        \label{eqn:MA_Absolute}
        \begin{cases}
            \theta_u^n= e^{\phi^{+}-\phi^{-}}\,\omega^n\\
            u\in\PSH(X,\theta), \sup_X u=0.
        \end{cases}
    \end{equation}
    where $\phi^+,\phi^-\in \PSH(X,C_1\omega)$ for a constant $C_1>0$ such that $\phi^+< C_1$. Assume that $\int_X e^{\phi^+-\phi^-}\om^n=\Vol(\alpha)$, and that $\lVert e^{\phi^+-\phi^-}\rVert_{L^p(\omega^n)}\leq D_1$ for some $p>1$ for a constant $D_1$. Letting $u\in\PSH(X,\theta)$ be the solution of \eqref{eqn:MA_Absolute}, then there exist positive constants $C_2,D_2$ such that
    \begin{equation}
        \label{eqn:Lap_Absolute}
        \theta_u \leq D_2\, e^{-\phi^--C_2\psi_{nK}}\, \omega 
    \end{equation}
    on $\Amp(\alpha)$. In particular, if $\phi^+,\phi^-$ are smooth on an open set $U$ then $u\in C^\infty\left(U\cap \Amp(\alpha)\right)$.

    \noindent
    Moreover, the constant $C_2$ only depends on $(\omega,\theta,\omega_Z,\theta_{\psi_{nK}}, C_1)$ and on the constants \textquotedblleft$a$\textquotedblright \, and \textquotedblleft$k_0$\textquotedblright \,  appearing in Theorem \ref{thm:Fujita_New} below, while the constant $D_2$ depends on the same quantities and on $(p, D_1)$.
\end{thm}
\noindent
The existence of $\psi_{nK}$ is proved in Proposition \ref{prop:PropOmegaK}.$(iv)$, while the existence of the solution $u$, which actually has minimal singularities, has been recalled in subsection \ref{ssec:CMA}. 

\subsection{Special Fujita Approximation}
As stated in the Introduction, a key tool in proving Theorem \ref{thm:MT} is provided by the following result.
\begin{thm}[{\cite[Thm. B]{Tru26}, \cite[Thm. B]{Tru26b}}]\label{thm:Fujita_New}
    Let $\beta=\{\eta\}$ be a big class on a compact K\"ahler manifold $Z$. Assume that there exists $\psi\in \PSH(Z,\eta)$ such that $\eta_\psi=\omega_Z+c[E]$ for a K\"ahler form $\om_Z$, $c>0$ and an effective divisor $E$. Then there exists a sequence $\{\varphi_k\}_{k\in\N}\subset \mA(Z,\eta)$ such that
    \begin{itemize}
        \item[i)] $\int_Z\eta_{\varphi_k}^n\longrightarrow \Vol(\beta)$ as $k\to +\infty$;
        \item[ii)] 
        $
        K_{W_k/Z}\leq 2nk_0c\, q_k^*E
        $
        as Weil divisors, for any $k\in\N$, where $q_k:W_k\to Z$ is the normalized blowup along the ideal sheaf associated with $\varphi_k$ and $k_0\in \Z_{>0}$ is a sufficiently large integer;
        \item[iii)] for any $k\in\N$ there exists $\varepsilon_k>0$ such that $\varphi_k\in \mA(Z,\eta-\varepsilon_k\om_Z)$;
        \item[iv)] there exists $0<a<1$ such that $\varphi_k\succcurlyeq a\psi$ for any $k$ large enough.
    \end{itemize}
\end{thm}
\noindent
The first point states that the sequence $\{\varphi_k\}_{k\in\N}$ defines a \emph{Nef Fujita Approximation} of $\beta$ (cf. also \cite{DNTT24}), while $(ii)$ is the key uniform control exploited in \cite{Tru26,Tru26b} to prove that such approximation is \emph{Special}. 
\begin{proof}
    Without loss of generality, let us assume $\sup_Z \psi=0$. Let also $0<d<1$ such that $d\omega_Z+(1-d)\eta$ is still a K\"ahler form. Then $d\psi\in \PSH(Z,\eta)$ as
    $
    \eta_{d\psi}=d\omega_Z+(1-d)\eta + dc[E]\geq 0.
    $
    Following \cite[proof of Thm. B]{Tru26b}, one can then construct a sequence 
    $$
    \varphi_k=\frac{1}{k+k_0}\left(k u_k+k_0\psi\right)\in \PSH(Z,\eta)
    $$
    satisfying the first two points for suitable q-psh functions $u_k$ with analytic singularities of type $\left(\cJ(kV_\eta),1/k\right)$ and $k_0$ large enough. Here $\mathcal{J}(kV_\eta)$ is the \emph{multiplier ideal sheaf} of $kV_\eta$, whose germs are generated by local holomorphic $L^2\left(e^{-kV_\eta}\om_Z^n\right)$-integrable functions. Moreover, enlarging $k_0$ yields $\varphi_k\in \mA(Z,\eta-\varepsilon_k\om_Z)$ for $\varepsilon_k\to 0$ as $k\to +\infty$. Indeed, as a consequence of \cite{Pop04} (cf. \cite[Lem. 4.3]{Tru26b}), we have $\eta_{u_k}\geq -\frac{C}{k}\om_Z$ for a uniform constant $C>0$, so it is enough to take $k_0>C$. Moreover, by \cite[Lem. B4]{BBJ15} we know that $u_k\succcurlyeq V_\eta\succcurlyeq d\psi$, from which we deduce that
    $$
    \varphi_k\succcurlyeq \frac{1}{k+k_0}(kV_\eta+k_0\psi)\succcurlyeq \frac{dk+k_0}{k+k_0}\psi
    $$
    for any $k\in\N$. Therefore, for any $d<a<1$ there exists $\bar{k}=\bar{k}(a)\in\N$ such that $\frac{dk+k_0}{k+k_0}\leq a$ if $k\geq \bar{k}$, and the last request follows. 
\end{proof}

\subsection{Proof of Theorem \ref{thm:MT}.}

\begin{proof}[Proof of Theorem \ref{thm:MT}]
    We will say that some constants are under control if they only depend on $(\om,\theta,\om_Z,\theta_{\psi_{nK}},C_1)$ and on the constants \textquotedblleft$a$\textquotedblright \, and \textquotedblleft$k_0$\textquotedblright\,  appearing in Theorem \ref{thm:Fujita_New}  . We will denote such constants by $C_i$, while we will indicate the constants by the letter $D_i$ if instead they also depend on $(p,D_1)$. 

    \noindent
    Note that, taking $U$ where $\phi^\pm$ are smooth, the smoothness of $u$ in $U\cap \Amp(\alpha)$ would follow from \eqref{eqn:Lap_Absolute} by standard Evans-Krylov theory and Schauder estimates.  

    \noindent
    \textbf{Step 1: set up the strategy assuming $\phi^{\pm}$ smooth.} Assume first that $\phi^{\pm}$ are smooth and consider the equivalent complex Monge-Ampère equation on $Z$ 
    $$
    \begin{cases}
        \eta_v^n=e^{\phi^+\circ \pi-\phi^-\circ \pi+\phi_{Z/X}}\om_Z^n\\
        v\in \PSH(Z,\eta), \sup_Z v=0
    \end{cases}
    $$
    where $\eta:=\pi^*\theta, \eta_v=\pi^*\theta_u$ and $\phi_{Z/X}$ is a suitable q-psh function such that $\tau+\ddc \phi_{Z/X}=[K_{Z/X}]$ for $\tau$ smooth form. Observe that there exists a constant $C_2$ under control such that $\phi^{\pm},\phi_{Z/X}\in \PSH(Z,C_2\om_Z)$. 
    Let $\phi_{Z/X,j}\in \PSH(Z,C_2\om_Z)\cap C^\infty(Z)$ decreasing to $\phi_{Z/X}$ (see for instance \cite[Thm. 1]{BK07}) and consider the complex Monge-Ampère equations
    $$
    \begin{cases}
        \eta_{v_j}^n=c_je^{\phi^+\circ \pi-\phi^-\circ \pi+\phi_{Z/X,j}}\om_Z^n,\\
        v_j\in \PSH(Z,\eta), \sup_Z v_j=0
    \end{cases}
    $$
    where $c_j$ are normalizing constants. Let then assume that there exist uniform constants $C_3,D_2$ such that
    \begin{equation}\label{eqn:Goallll}
        \eta_{v_j}\leq D_2e^{-\phi^-\circ \pi-C_3\phi_E}\om_Z
    \end{equation}
    on $Z\setminus \mathrm{Supp}(E)$ where $\phi_E\in \PSH(Z,\pi^*\theta-\om_Z)$ is such that $c[E]=\pi^*\theta-\om_Z+\ddc \phi_E$. We normalize $\phi_E$ so that $\phi_E=\psi\circ \pi$. Then, since $\phi^\pm$ assumed to be smooth and $\phi_{Z/X,j}\searrow \phi_{Z/X}$, by the stability of solutions to complex Monge-Ampère equations (see \cite[Thm. C]{GZ12}, absolute case of Theorem \ref{thm:Stability}), we obtain that $\eta_{v_j}\to \eta_v$ weakly as $j\to +\infty$. We infer that
    $$
    \pi^*\theta_u=\eta_v\leq D_2e^{-\phi^-\circ \pi-C_3\phi_E}\om_Z=D_2e^{-\phi^-\circ \pi-C_3\psi\circ \pi}\pi^*\theta_\psi
    $$
    over $Z\setminus \mathrm{Supp}(E)=\pi^{-1}\Amp(\alpha)$, i.e.
    $
    \theta_u\leq D_2e^{-\phi^--C_3\psi}\theta_\psi
    $
    over $\Amp(\alpha)$. Proposition \ref{prop:Bound_Lap} then gives \eqref{eqn:Lap_Absolute}. For the case $\phi^{\pm}$ smooth it then remains to prove \eqref{eqn:Goallll}.

    \noindent
    \textbf{Step 2: proof of \eqref{eqn:Goallll}, $\phi^{\pm}$ smooth.}
    Let $\{\varphi_k\}_{k\in\N}\subset \mA(Z,\eta-\varepsilon_k\om_Z)$ be the sequence of functions with analytic singularities given by Theorem \ref{thm:Fujita_New}. Consider the complex Monge-Ampère equations with prescribed singularities
    $$
    \begin{cases}
        \eta_{v_{j,k}}^n=c_{j,k}\,e^{\phi^+\circ \pi-\phi^-\circ \pi+\phi_{Z/X,j}}\om_Z^n,\\
        v_{j,k}\in \PSH\left(Z,\eta,P_\eta[\varphi_k]\right), \sup_Z v_{j,k}=0.\\
        \lvert v_{j,k}-\varphi_k\rvert\leq C
    \end{cases}
    $$
    where $c_{j,k}$ are normalizing constants. Observe that by the construction given in Theorem \ref{thm:Fujita_New} (in particular the point $(ii)$), we know that the setting of Theorem \ref{thm:Lap_PreSingb_New} is satisfied for $\varphi=\varphi_k, \psi=\phi_E, \theta=\eta$ and $b=2nk_0$. Thus, we get positive constants $C_{j,k}, C_4=b(n-1)$ such that
    \begin{equation}\label{eqn:est_jk}
        \eta_{v_{j,k}}\leq C_{j,k}e^{-C_4\phi_E}\om_Z
    \end{equation}
    over $Z\setminus \mathrm{Supp}(E)=:\Omega$. Moreover, the same Theorem \ref{thm:Lap_PreSingb_New} also says that $\eta_{v_{j,k}}$ is K\"ahler on $\Omega$. 
    Therefore, by Siu's inequality \cite[pp. 98-99]{Siu87} (see also \cite[Lem. 14.5]{GZ17})
    \begin{equation}
        \label{eqn:Est_2b_New}
        \Delta_{\eta_{v_{j,k}}}\left(\log \tr_{\om_Z}\eta_{v_{j,k}}\right)\geq -\frac{\tr_{\om_Z}\left(\Ric(\eta_{v_{j,k}})\right)}{\tr_{\om_Z}\left(\eta_{v_{j,k}}\right)}-C_5\tr_{\eta_{v_{j,k}}}\left(\om_Z\right)
    \end{equation}
    on $\Omega$ for a constant $C_5>0$ given by a lower bound on the bisectional holomorphic curvature of $\om_Z$.

    \noindent
    To simplify notation we set $\om:=\om_Z,\om':=\eta_{v_{j,k}}$ in the following calculations.
    As
    $$
    -\Ric(\om')=-\Ric(\om)+\ddc \phi^+\circ \pi-\ddc \phi^-\circ \pi+\ddc \phi_{Z/X,j}\geq -C_6\om - \ddc \phi^-\circ \pi
    $$
    and $n\leq \tr_{\om'}(\om)\tr_\om(\om')$, we have
    \begin{equation}
        \label{eqn:Est_3b_New}
        -\frac{\tr_{\om}\left(\Ric(\om')\right)}{\tr_{\om}\left(\om'\right)}\geq -C_6 \frac{n}{\tr_{\om}\left(\om'\right)}-\frac{\Delta_{\om}(\phi^-\circ \pi)}{\tr_{\om}(\om')}\geq -C_6\,\tr_{\om'}\left(\om\right)-\frac{\Delta_{\om}(\phi^-\circ \pi)}{\tr_{\om}(\om')}.
    \end{equation}
    Similarly to \cite[Lem. 3.2]{Paun08}, we take the trace, with respect to $\om$, of the inequality 
    $$
    0\leq C_2\om+\ddc \phi^-\circ \pi \leq \tr_{\om'}\left(C_2\om+\ddc\phi^-\circ \pi\right)\om'
    $$
    to obtain
    \begin{equation}
        \label{eqn:Est_4b_New}
        \Delta_{\om'}(\phi^-\circ \pi)\geq C_2\frac{n}{\tr_{\om}(\om')}+\frac{\Delta_{\om}(\phi^-\circ \pi)}{\tr_{\om}(\om')}-C_2\tr_{\om'}(\om)\geq \frac{\Delta_{\om}(\phi^-\circ \pi)}{\tr_{\om}(\om')}-C_2\tr_{\om'}(\om).
    \end{equation}
    Combining \eqref{eqn:Est_2b_New}, \eqref{eqn:Est_3b_New} and \eqref{eqn:Est_4b_New} we get 
    \begin{equation*}
        \Delta_{\om'}\left(\log\tr_{\om}(\om')+\phi^-\circ \pi\right)\geq -\left(C_2+C_5+C_6\right)\tr_{\om'}(\om).
    \end{equation*}
    Setting $C_7:=C_2+C_5+C_6+1$, it follows that 
    \begin{equation}
        \label{eqn:Est_5b}
        \Delta_{\om'}\left(\log \tr_{\om}\left(\om'\right)+\phi^-\circ \pi+(C_7+t)(\phi_E-v_{j,k})\right)\geq -(C_7+t) \,n + (1+t)\tr_{\om'}\left(\om\right)
    \end{equation}
    as
    $$
    \Delta_{\om'}(\phi_E-v_{j,k})= \tr_{\om'}\left(\pi^*\theta-\om+\ddc \phi_E\right)+\tr_{\om'}(\om)-\tr_{\om'}\left(\om'\right)=\tr_{\om'}(\om)-n
    $$
    over $\Omega$. Here we used that $\pi^*\theta-\om+\ddc \phi_E=c[E]$ and that $\eta=\pi^*\theta$.

    \noindent
    We then observe that $\phi_E-v_{j,k}\leq C'_{j,k}+ \phi_E-\varphi_k$ for constants $C'_{j,k}$. But by Theorem \ref{thm:Fujita_New} we also know that there exists a constant $0<a<1$ such that $\varphi_k\succcurlyeq a\phi_E$ for any $k\in\N$ large enough. Thus, thanks also to \eqref{eqn:est_jk}, we have that
    \begin{align*}
        H_t&:=\log \tr_{\om}(\om')+\phi^-\circ \pi + (C_7+t)(\phi_E-v_{j,k})\leq C_{j,k}+(C_7+t)(C_{j,k}''+(1-a)\phi_E)-C_4\phi_E\\
        &\leq C_{j,k,t}+\left((C_7+t)(1-a)-C_4\right)\phi_E.
    \end{align*}
    We deduce that for $t_0:=\max\{0,\frac{1+C_4}{1-a}-C_7\}$ (which is under control) the function $H:=H_{t_0}$ admits a maximum point $x_M$ in $\Omega$, as $\phi_E\to -\infty$ approaching $X\setminus \Omega=\mathrm{Supp}(E)$. From the maximum principle, we thus have
    $$
    \tr_{\om'}(\om)(x_M)\leq \frac{(C_7+t_0)n}{1+t_0}=:C_8,
    $$
    from which we infer that
    $$
    \tr_{\om}(\om')(x_M)\leq \frac{\om'^n}{\om^n}(x_M)\left(\tr_{\om'}(\om)(x_M)\right)^{n-1}\leq C_8^{n-1}c_{j,k}e^{\phi^+\circ \pi(x_M)-\phi^-\circ \pi(x_M)+\phi_{Z/X,j}(x_M)}
    $$
    exploiting again \cite[Lem. 14.4]{GZ17}. In particular,
    \begin{equation}
        \label{eqn:Uffa}
        H_{t_0}\leq H_{t_0}(x_M)\leq (n-1)\log C_8 +\log c_{j,k}+\phi^+\circ \pi(x_M)+\phi_{Z/X,j}(x_M)+ (C_7+t_0)(\phi_E-v_{j,k})(x_M).
    \end{equation}
    By hypothesis $\phi^+\circ \pi\leq C_1$, while for any $j\in\N$ fixed $c_{j,k}=c_j\int_Z \eta_{\varphi_k}^n/\Vol(\alpha)$ converges to $c_j$ as $k\to +\infty$ thanks to the first point in Theorem \ref{thm:Fujita_New}. Moreover, since $\phi_{Z/X,j}$ decreases to $\phi_{Z/X}$, $c_j\to 1$ as $j\to +\infty$. Therefore, we can then control $c_{j,k}$ uniformly in $j,k$. Furthermore, by Hartogs Theorem $\sup_Z \phi_{Z/X,j}\to \sup_Z \phi_{Z/X},$ and the latter only depends on $(\om, \theta_\psi,\pi)$. Summarizing, from \eqref{eqn:Uffa} we get
    \begin{equation}\label{eqn:Trap}
        \tr_{\om}(\om')\leq C_9 e^{-\phi^-\circ \pi+C_{10}\left(\phi_E-v_{j,k}\right)(x_M)+C_{10}\left(v_{j,k}-\phi_E\right)}
    \end{equation}
    over $\Omega$, where $C_9,C_{10}=C_7+t_0$ are under control. Then, as a consequence of Theorem \ref{thm:CMAeqnPS}, there exists $D_3>0$ such that $v_{j,k}\geq P_\eta[\varphi_k]-D_3$ for any $j\geq j_0$ and any $k\gg 1$ large enough. Thus, since $\phi_E\in \PSH(Z,\eta-\om_Z)\subset \PSH(Z,\eta)$, from Proposition \ref{prop:ModelType} we deduce that
    $$
    (\phi_E-v_{j,k})(x_M)\leq \left(P_\eta[\phi_E]-P_\eta[\varphi_k]\right)(x_M)+D_3\leq D_3,
    $$
    where the last inequality follows from $\phi_E\preccurlyeq \varphi_k$ for any $k$ large. In conclusion, from \eqref{eqn:Trap} we obtain    \begin{equation}\label{eqn:StillOne}
        \tr_{\om_Z}(\eta_{v_{j,k}})\leq D_4e^{-\phi^-\circ \pi-C_{10}\phi_E}.
    \end{equation}
    As a consequence of Lemma \ref{lem:ANSMS} and of \cite[Thm. 2.3]{DDNL17b} we also know that
    $$
    \int_Z \eta_{V_\eta}^r\wedge \eta_{\varphi_k}^{n-r}=\int_Z \eta_{V_\eta}^r\wedge \eta_{P_\eta[\varphi_k]}^{n-r}\longrightarrow \Vol(\beta)
    $$
    for $r=0,\dots,n$. Thus, we can apply Theorem \ref{thm:Stability} to deduce that $\eta_{v_{j,k}}\to\eta_{v_j}$ weakly. Hence, letting $k\to +\infty $ in \eqref{eqn:StillOne} we obtain \eqref{eqn:Goallll}.

    \noindent
    \textbf{Step 3: the general case.} In the general setting of $\phi^{\pm}$ as in the statement, we proceed by a further approximation. We first observe that by Lemma \ref{lem:For_General_p} below there are sequences
    $$
    \{\tilde{\phi}^{\pm}_k\}_k\subset \PSH(X,2C_1\om)\cap \mA(X,2C_1\om)\cap C^\infty\left(X\setminus\{\tilde{\phi}^{\pm}_k=-\infty\}\right)
    $$
    such that $\tilde{\phi}^{\pm}_k\searrow \phi^\pm$ as $k\to +\infty$ and such that $\lVert e^{\tilde{\phi}_k^+-\tilde{\phi}_k^-} \rVert_{L^{\frac{p+1}{2}}(\om^n)}\leq D_4$ uniformly for $k\gg 1$ large. For $\varepsilon>0$ small we then define $\phi^{\pm}_k:=\max_{\varepsilon}\left(\tilde{\phi}^{\pm}_k,-k\right)$ where $\max_{\varepsilon}(\cdot, \cdot)$ is the regularized maximum function (cf. for instance \cite[Def. 3.6]{BouckNotes}) such that $\max_\varepsilon(u,v)=u$ if $u\geq v+\epsilon$, $\max_\varepsilon(u,v)=v$ if $v\geq u+\epsilon$. We obtain that $\phi^{\pm}_k\in\PSH(X,2C_1\om)\cap C^\infty(X)$, and from the inequalities
    $$
    \max_\varepsilon(\tilde{\phi}^+_k,-k)-\max_\varepsilon(\tilde{\phi}^-_k,-k)\leq \max(\tilde{\phi}^+_k+\varepsilon,-k+\varepsilon)-\max(\tilde{\phi}^-_k,-k)\leq \max(\tilde{\phi}_k^+-\tilde{\phi}^-_k+\varepsilon, \varepsilon),
    $$
    we deduce that
    \begin{multline*}
        \lVert e^{\phi^+_k-\phi^-_k} \rVert_{L^{\frac{p+1}{2}}(\om^n)}^{\frac{p+1}{2}}\leq  \lVert e^{\max(\tilde{\phi}_k^+-\tilde{\phi}^-_k+\varepsilon, \varepsilon)} \rVert_{L^{\frac{p+1}{2}}(\om^n)}^{\frac{p+1}{2}}\leq e^{\frac{p+1}{2}\varepsilon}\left( \lVert e^{\tilde{\phi}_k^+-\tilde{\phi}^-_k} \rVert_{L^{\frac{p+1}{2}}(\om^n)}^{\frac{p+1}{2}} +\int_X \om^n\right)\\
        \leq e^{\frac{p+1}{2}\varepsilon}\left( D_4^{\frac{p+1}{2}}+\Vol\left(\{\om\}\right)\right)
    \end{multline*}
    for any $k\gg 1$ large enough.
    In particular, the $L^{\frac{p+1}{2}}(\om^n)$-norm of $e^{\phi^+_k-\phi_k^-}$ is uniformly bounded by a constant $D_5$ under control. Moreover, by construction, for any $j\in\N$ large fixed, and any $k\geq j$ we have
    $
    \tilde{\phi}^\pm_k\leq \phi^\pm_k\leq \max_\varepsilon(\tilde{\phi}_j^\pm, -k),
    $
    from which we deduce that any weak limit $w^{\pm}$ of $\phi^{\pm}_k$ satisfies
    $
    \phi^\pm\leq w^\pm\leq \tilde{\phi}^\pm_j.
    $
    Indeed $\max_\varepsilon(\tilde{\phi}^\pm_j,-k)\to \tilde{\phi}^\pm_j$ as $k\to +\infty$ since the set $U_{j,k,\varepsilon}:=\{\phi_j\geq -k+\varepsilon\}$ increases to $\{\phi_j>-\infty\}$. Letting $j\to +\infty$ we infer that $\phi^{\pm}_k\to \phi^\pm$ weakly.

    \noindent
    Thus, letting $d_k\in\R$ such that $\int_X e^{\phi^+_k-\phi^-_k+d_k}\om^n=\int_X e^{\phi^+-\phi^-}\om^n=\Vol(\alpha)$ for any $k\gg 1$ large enough, we infer that $d_k\to 0$ as $k\to +\infty$ and that the $L^{\frac{p+1}{2}}(\om^n)$-norm of $e^{\phi^+_k-\phi_k^-+d_k}$ is uniformly bounded by a constant $D_6$ for any $k\gg 1$ large enough. Since the functions $\phi^{\pm}_k$ are smooth, we can apply the previous steps to the complex Monge-Ampère equations
    $$
        \begin{cases}
            \theta_{u_k}^n = e^{\phi^{+}_k-\phi_k^{-}+d_k}\,\omega^n,\\
            u_k\in\PSH(X,\theta), \sup_X u_k=0,
        \end{cases}
    $$
    to deduce that $\theta_{u_k}\leq D_7 e^{-\phi_k^--C_{10}\psi}\theta_\psi$ for any $k\gg 1$ large enough on $\Amp(\alpha)$. Applying Theorem \ref{thm:Stability} (i.e. actually \cite[Thm. C]{GZ12}), it follows that $u_k\to u$, $\theta_{u_k}\to \theta_u$ weakly. Hence $\theta_u\leq D_7 e^{-\phi^--C_{10}\psi}\theta_\psi$ on $\Amp(\alpha)$, and Proposition \ref{prop:Bound_Lap} concludes the proof.
\end{proof}
\begin{lem}\label{lem:For_General_p}
    Let $\phi^{\pm}\in \PSH(X,\om)$ such that $\lVert e^{\phi^+-\phi^-}\rVert_{L^p(\om^n)}\leq C_1$ for a certain $p>1$ and a constant $C_1>0$. Then there exist decreasing sequences $\{\phi^{\pm}_k\}_{k\in\N}\subset \PSH(X,2\om)$ such that
    \begin{itemize}
        \item[i)] $\phi^+_k\searrow \phi^+,\phi^-_k\searrow \phi^-$ as $k\to +\infty$;
        \item[ii)] $\phi^{\pm}_k$ have analytic singularities and $\phi^{\pm}_k\in C^\infty\left(X\setminus\{\phi^\pm_k=-\infty\}\right)$;
        \item[iii)] $\lVert e^{\phi^+_k-\phi^-_k} \rVert_{L^{(p+1)/2}(\om^n)}\leq C_2$ for any $k\gg 1$ large enough where $C_2$ only depends on $\left(C_1,\{\om\}\right)$. 
    \end{itemize}
\end{lem}
\begin{proof}
    By Demailly regularization Theorem \cite{Dem92} there exists $\phi^{\pm}_k\in \PSH(X,2\om)$ with analytic singularities of type $\left(\mathcal{J}(2^k \phi^{\pm}),\frac{1}{2^k}\right)$ converging to $\phi^\pm$. As observed in \cite[Thm. 3.2]{DP04} such sequences decreasingly converges to $\phi^{\pm}$ and they are smooth on the Zariski open sets $X\setminus \{\phi^\pm=-\infty\}$. 

    \noindent
    We can now prove $(iii)$. By H\"older inequality we have
    \begin{align*}
        \int_Xe^{\frac{p+1}{2}\left(\phi^+_k-\phi^-_k\right)}\om^n&\leq \left(\int_X e^{p(\phi^+-\phi^-)}\om^n\right)^{\frac{p+1}{2p}}\left(\int_X e^{\frac{p(p+1)}{p-1}\left(\phi_k^+-\phi^+-\phi_k^-+\phi^-\right)}\om^n\right)^{\frac{p-1}{2p}}\\
        &\leq C_1^{\frac{p+1}{2}}\left(\int_X e^{\frac{p(p+1)}{p-1}\left(\phi_k^+-\phi^+\right)}\om^n\right)^{\frac{p-1}{2p}}
    \end{align*}
    for any $k\in\N$. Letting $k\geq k_0:=\log_2\left\lceil\frac{p(p+1)}{p-1}\right\rceil$, we then have
    $$
    \int_X e^{\frac{p(p+1)}{p-1}\left(\phi_k^+-\phi^+\right)}\om^n\leq \int_X e^{2^{k_0}\left(\phi_{k_0}^+-\phi^+\right)}\om^n<+\infty,
    $$
    where the finiteness follows from the fact that $\phi_{k_0}^+$ has analytic singularities of type $\left(\mathcal{J}(2^{k_0} \phi^+),\frac{1}{2^{k_0}}\right)$. Hence, $\limsup_{k\to +\infty}\lVert e^{\phi_k^+-\phi^-_k} \rVert_{L^{\frac{p+1}{2}}(\om^n)}\leq C_1 \Vol(\{\om\})^{\frac{p-1}{p(p+1)}} $, which clearly concludes the proof.
\end{proof}

\section{Smooth currents}\label{sec:Applications}
\noindent
In this section we gather some natural consequences of Theorem \ref{thm:MT}.

\subsection{Calabi's conjecture in big classes}\label{ssec:Calabi}

Letting $u\in \PSH(X,\theta)$, the Monge-Ampère measure $\theta_u^n$ may induce a singular metric on the canonical line bundle $K_X$. Following \cite{Berm13, BBJ15}, this happens if locally
\begin{equation}
    \label{eqn:Ricci}
    \theta_u^n\overset{loc}{=}e^{-f}i^{n^2}\Omega\wedge \Omega
\end{equation}
where $f\in L^1_{loc}$ while $\Omega$ is a nowhere zero local holomorphic section of $K_X$. For such functions we say that $\theta_u$ has \emph{well-defined Ricci curvature} $\Ric(\theta_u)$. The latter is a global closed real $(1,1)$-current locally expressed as $\ddc f$ according to \eqref{eqn:Ricci}. In open sets where $\theta_u$ is Kähler, $\Ric(\theta_u)$ recovers the usual definition of the Ricci curvature in Kähler Geometry.
\smallskip

\noindent
The following result may be thought of as the solution to Calabi's Conjecture in big classes.
\begin{cor}\label{thm:Calabi}
    Let $\tau\in c_1(X)$ be a smooth closed $(1,1)$-form. Then there exists a unique positive and closed current $T\in \alpha$ with minimal singularities that is a Kähler form on $\Amp(\alpha)$ such that
    $$
    \Ric(T)=\tau.
    $$
\end{cor}
\noindent
As $T$ is Kähler on $\Amp(\alpha)$, $\Ric(T)$ is the classical Ricci curvature on the Zariski open set $\Amp(\alpha)$.
\begin{proof}
    By the $\partial \bar{\partial}$-Lemma $\tau=\Ric(\omega)+\ddc \rho$ for a smooth function $\rho\in C^\infty(X)$. Therefore $T=\theta_u$ for $u\in PSH(X,\theta)$ with minimal singularities satisfies $\Ric(T)=\tau$ if and only if $u$ solves
    $$
    \begin{cases}
        \theta_u^n=e^{-\rho+c}\omega^n\\
        u\in \PSH(X,\theta), \sup_X u=0
    \end{cases}
    $$
    where $c\in \R$ is a normalizing constant so that $\int_X e^{-\rho+c}\omega^n=\Vol(\alpha)$. Theorem \ref{thm:MT} then gives that $\theta_u$ is K\"ahler on $\Amp(\alpha)$.
\end{proof}

\subsection{\emph{Smooth currents} with minimal singularities}
As said in the Introduction, for a big class $\alpha$ we then define the set of \emph{smooth currents} with minimal singularities as
$$
\mathcal{R}_\alpha:=\left\{T\in \alpha \text{ positive, closed, with minimal singularities, Kähler over}\, \Amp(\alpha)\right\}
$$
and we obtain the following consequence of Corollary \ref{thm:Calabi} (and hence of Theorem \ref{thm:MT}).
\begin{cor}\label{cor:Big_Similar_Kähler}
    The set
    $
    \mathcal{R}_\alpha
    $
    is nonempty.
    In particular
    \begin{equation}
        \label{eqn:Volume}
        \Vol(\alpha)=\int_{\Amp(\alpha)}T^n
    \end{equation}
    for any $T\in \mathcal{R}_\alpha$.
\end{cor}
\begin{proof}
    Any current $T$ produced in Corollary \ref{thm:Calabi} belongs to $\mathcal{R}_\alpha$. Then $\Vol(\alpha)=\int_X \langle T^n\rangle=\int_{\Amp(\alpha)}T^n$ for each element $T\in\mathcal{R}_\alpha$ as $T$ has minimal singularities and as the non-pluripolar product $\langle \cdots\rangle$ does not charge the analytic set $\mathrm{E}_{\mathrm{nK}}(\alpha)=X\setminus \Amp(\alpha)$.
\end{proof}

\section{(Log) Kähler-Einstein metrics in big cohomology classes}\label{sec:Log_KE}
\noindent
As already mentioned in the Introduction and similarly to the Kähler setting, we give the following definition. 
\begin{defi}\label{defi:Log_KE}
    Let $\alpha$ be a big cohomology class and let $\Delta$ be an $\R$-divisor. A closed and positive current $T\in \alpha$ is said to be a \emph{log Kähler-Einstein metric} for the log pair $(X,\Delta)$ if
    \begin{itemize}
        \item[i)] $\Ric(T)=\lambda\, T+[\Delta] $ for $\lambda\in \R$;
        \item[ii)] $\int_X T^n=\Vol(\alpha)$;
        \item[iii)] $T$ is K\"ahler on $\Amp(\alpha)\cap \left(X\setminus \mathrm{Supp}(\Delta)\right) $.
    \end{itemize}
\end{defi}
\noindent
This definition extends the usual definition in the K\"ahler setting, i.e. when $\alpha$ is Kähler. Note that the condition $(i)$ also implicitly says that $T$ has well-defined Ricci curvature, and that $T^n$ is meant in the sense of non-pluripolar product (cf. subsection \ref{ssec:NP_Vol}).
\smallskip

\noindent
A closed and positive current $T\in \alpha$ such that $(i)$ and $(ii)$ hold will be said to be \emph{weak} log K\"ahler-Einstein metric in this paper. The following well-known result shows how weak log K\"ahler-Einstein metrics are given as solutions to suitable complex Monge-Ampère equations.
\begin{lem}\label{lem:Weak_Log_KE_vs_CMAE}
    Let $\alpha$ be a big cohomology class and let $\Delta$ be an $\R$-divisor such that $c_1(X,\Delta)=\lambda\alpha$ for $\lambda\in \R$. Let $\theta\in \alpha$ be a smooth and closed form, let $\phi_\Delta^\pm$ q-psh functions such that $[\Delta^\pm]=\tau^\pm_\Delta+\ddc \phi_\Delta^\pm$ for closed smooth forms $\tau^\pm_\Delta$ where $\Delta^\pm$ are effective $\R$-divisors with no common prime divisors in their supports such that $\Delta=\Delta^+-\Delta^-$, and let $\rho\in C^\infty(X)$ such that $\tau_\Delta^+-\tau_\Delta^-+\lambda\theta=\Ric(\omega)+\ddc \rho$.

    \noindent
    Then a closed and positive current $T=\theta_u\in \alpha$ satisfies $\Ric(T)=\lambda T+[\Delta]$ if and only if $u\in \PSH(X,\theta)$, up to adding a constant, solves
    \begin{equation}\label{eqn:MA_lambda_non_zero}
        \begin{cases}
            \theta_u^n=e^{-\lambda u+\phi_\Delta^--\phi_\Delta^+-\rho}\,\omega^n\\
            u\in \PSH(X,\theta)
        \end{cases}
    \end{equation}
    if $\lambda\neq 0$, whereas if $\lambda=0$, it solves
    \begin{equation}\label{eqn:MA_lambda_zero}
        \begin{cases}
            \theta_u^n=e^{c+\phi_\Delta^--\phi_\Delta^+-\rho}\,\omega^n\\
            u\in \PSH(X,\theta), \sup_X u=0
        \end{cases},
    \end{equation}
    for a constant $c\in \R$.
\end{lem}
As defined in the Introduction, $c_1(X,\Delta)=-\{K_X+\Delta\}$.
\begin{proof}
    It easily follows from the definition of the Ricci curvature (see subsection \ref{ssec:Calabi}).
\end{proof}

\noindent
To state our results on these log Kähler-Einstein metrics, we need to recall the singularities of pairs, considering also a twist by the class $\alpha$.
\begin{defi}\label{defi:Twisted_Sing_Pairs}
    Let $\Delta$ be an $\R$-divisor, $\alpha$ be a big class and let $\lambda\in \R$. We say that the twisted log pair $(X,\Delta+\lambda \alpha)$ is \emph{Kawamata log terminal (Klt)} if
    $$
    e^{-\lambda V_\theta+\phi_\Delta^--\phi_\Delta^+}\in L^1
    $$
    where $\theta$ is a smooth and closed form representing $\alpha$ while $\phi_\Delta^\pm$ are q-psh functions associated to the divisor $\Delta$ as in Lemma \ref{lem:Weak_Log_KE_vs_CMAE}. 

    \noindent
    We say that twisted log pair $(X,\Delta+\lambda \alpha)$ is \emph{log canonical} if $\left(X,(1-\varepsilon)(\Delta+\lambda \alpha)\right)$ is Klt for every sufficiently small $\varepsilon>0$.
\end{defi}
\noindent
Note that Definition \ref{defi:Twisted_Sing_Pairs} does not depend on the choice of the reference forms $\theta,\tau^\pm_\Delta$. When $\lambda=0$ or when $\alpha$ is K\"ahler (actually, big and nef can be shown to be enough), we recover the classical definition for pairs. Namely, the pair $(X,\Delta)$ is log canonical (resp. Kawamata log terminal) if for some (equivalently, any) log resolution $\pi:Y\to X$ of the pair $(X,\Delta)$\footnote{proper bimeromorphic holomorphic map from a compact Kähler manifold such that the exceptional divisors and the strict transform of $\Delta$ form a simple normal crossing $\R$-divisor.} we have
\begin{equation}
    \label{eqn:On_The_Log_Resolutio}
    K_Y+\sum_{j}a_jF_j=\pi^*\left(K_X+\Delta\right)
\end{equation}
for coefficients $a_j\leq 1$ (resp. $a_j<1$) where $\Delta_Y':=\sum_j a_j F_j$ is the sum of the strict transform $\Delta_Y$ of $\Delta$ and of a $\pi$-exceptional divisor. Note that here the boundary $\Delta$ is not assumed to be effective, so this definition may sometimes differ from the one given in the literature.
\smallskip

\subsubsection{Case $\lambda=0$.}
The following result deals with the case $\lambda=0$ in \eqref{eqn:Coho_Cond}, i.e. with the log Calabi-Yau case.
\begin{thm}\label{thm:CY_Case}
    Let $\alpha$ be a big cohomology class and let $(X,\Delta)$ be a log pair such that $c_1(X,\Delta)=0$.    
     Then $\alpha$ admits a unique log Kähler-Einstein metric for $(X,\Delta)$ if and only if $(X,\Delta)$ is Klt. Moreover in such case the current has minimal singularities.

    \noindent
    In particular, if $X$ is Calabi-Yau, i.e. $c_1(X)=0$, then any big cohomology class admits a unique Ricci-flat Kähler-Einstein metric with minimal singularities.
\end{thm}
\begin{proof}
    As an immediate consequence of Lemma \ref{lem:Weak_Log_KE_vs_CMAE}, a necessary condition to have a log Kähler-Einstein metric for $(X,\Delta)$ is that the measure on right-hand side in \eqref{eqn:MA_lambda_zero} has finite total mass, i.e. $(X,\Delta)$ is Klt. Conversely, if $(X,\Delta)$ is Klt then we can pick $c\in \R$ such that $\int_X e^{c+\phi_\Delta^--\phi_\Delta^+-\rho}\, \omega^n=\Vol(\alpha)$ and, since $\phi^+_\Delta$ has analytic singularities, an application of the resolution of the strong openness conjecture \cite{GZ14} shows that the right-hand side has $L^p$-density for some $p>1$ (see \cite[Cor. B.2]{BBJ15}). In particular the equation \eqref{eqn:MA_lambda_zero} admits a solution with minimal singularities $u\in\PSH(X,\theta)$ by what recalled in subsection \ref{ssec:CMA}. Then, Theorem \ref{thm:MT} implies that $\theta_u$ is K\"ahler on $\Amp(\alpha)\cap \left(X\setminus \mathrm{Supp}(\Delta)\right)$, which concludes the proof.
\end{proof}

\subsubsection{Case $\lambda>0$.}
In the case $\lambda>0$, there are well-known obstructions to the existence of (log) Kähler-Einstein metrics as illustrated, for instance, by the Fano case. As in the proof of \ref{thm:CY_Case}, the first obstruction in the Kähler setting is given by the finiteness of the Monge-Ampère measure, i.e. the log pair $(X,\Delta)$ must be Klt. However, in the big setting, the class $\alpha$ will also contribute to the singularities of the Monge-Ampère measure, so the twist introduced in Definition \ref{defi:Twisted_Sing_Pairs} is necessary. 

\begin{thm}\label{thm:Fano}
    Let $\alpha$ be a big cohomology class and let $(X,\Delta)$ be a log pair such that $c_1(X,\Delta)=\lambda \, \alpha$ for $\lambda>0$.
    \begin{itemize}
        \item[(i)] If there exists a closed and positive current $T\in \alpha$ such that $\Ric(T)=\lambda T+[\Delta]$ then the twisted log pair $(X,\Delta+\lambda\alpha)$ is Klt.
        \item[(ii)] Any weak log K\"ahler-Einstein metric for $(X,\Delta)$ is a log K\"ahler-Einstein metric for $(X,\Delta)$. Moreover $T$ has minimal singularities. 
    \end{itemize}
\end{thm}
\noindent
Rephrasing the second point, a closed and positive current with full Monge-Ampère mass $T\in \alpha$ such that $\Ric(T)=\lambda T+[\Delta]$ is K\"ahler on $\Amp(\alpha)\cap \left(X\setminus \mathrm{Supp}(\Delta)\right)$.
\begin{proof}
    By Lemma \ref{lem:Weak_Log_KE_vs_CMAE} and with the same notations, if a closed and positive current $T=\theta_u$ in $\alpha=\{\theta\}$ satisfies $\Ric(T)=\lambda T+[\Delta]$ then
    $$
    \Vol(\alpha)\geq\int_X \theta_u^n\geq C \int_X e^{-\lambda V_\theta+ \phi_\Delta^--\phi_\Delta^+}\, \omega^n
    $$
    for a positive constant $C>0$. Hence $(X,\Delta+\lambda\alpha)$ must be Klt, concluding the proof of $(i)$.

    \noindent
    Next let $T=\theta_u$ be a closed and positive current with full Monge-Ampère mass such that $u$ solves \eqref{eqn:MA_lambda_non_zero}. By point $(i)$ the twisted log pair $(X,\Delta+\lambda \alpha)$ is Klt. Moreover as a consequence of \cite[Cor. B.2]{BBJ15} the density $e^{-\lambda u+\phi_\Delta^--\phi_\Delta^+-\rho}$ belongs to $L^p$ for some $p>1$, which implies that $T$ has minimal singularities (see subsection \ref{ssec:CMA}). We can then fix a decreasing sequence $\{\tilde{u}_k\}_{k\in\N}$ of smooth q-psh functions converging to $u$, and consider the complex Monge-Ampère equations
    $$
    \begin{cases}
        \theta_{u_k}^n=e^{-\lambda \tilde{u}_k+\phi_\Delta^--\phi^+_\Delta-\rho+c_k}\om^n,\\
        u_k\in\PSH(X,\theta), \sup_X u_k =\sup_X u,
    \end{cases}
    $$
    where $c_k$ are normalizing constants such that $\int_X e^{-\lambda \tilde{u}_k+\phi_\Delta^--\phi_\Delta^+-\rho +c_k}\om^n=\Vol(\alpha)$. Observe that since $\tilde{u}_k\searrow u$, $c_k\to 0$ as $k\to +\infty$ and
    $$
    \lVert e^{-\lambda \tilde{u}_k+\phi_\Delta^--\phi_\Delta^+-\rho +c_k} \rVert_{L^p(\om^n)}\leq e^{c_k}\lVert e^{-\lambda u+\phi_\Delta^--\phi_\Delta^+-\rho} \rVert_{L^p(\om^n)}
    $$
    for any $k\in\N$. Thus, by Theorem \ref{thm:Stability}, i.e. \cite[Thm. C]{GZ12}, $u_k$ weakly converges to a function $v\in \PSH(X,\theta)$ such that $\theta_v^n=e^{-\lambda u+\phi_\Delta^--\phi_\Delta^+-\rho} \om^n$. Since $\sup_X v=\sup_X u$, by uniqueness of the solution, we deduce that $v=u$. Hence, by Theorem \ref{thm:MT}, it follows that 
    $$
    \theta_{u_k}\leq D_2 e^{-\lambda \tilde{u}_k-\phi^+_\Delta-C_2\psi_{\mathrm{nK}}}\om\leq D_2 e^{-\lambda u-\phi^+_\Delta-C_2\psi_{\mathrm{nK}}}\om\leq D_3 e^{-\lambda V_\theta-\phi^+_\Delta-C_2\psi_{\mathrm{nK}}}\om \leq D_3 e^{-\phi^+_\Delta-(C_2+\lambda)\psi_{\mathrm{nK}}}\om
    $$
    on $\Amp(\alpha)$, where $\psi_{\mathrm{nK}}\in\PSH(X,\theta),\sup_X \psi_{\mathrm{nK}}=0$ is taken as in the statement of Theorem \ref{thm:MT}. Letting $k\to +\infty$, we obtain a similar Laplacian estimate for $\theta_u$ on $\Amp(\alpha)$, from which, using also the complex Monge-Ampère equation and \cite[Lem. 14.4]{GZ17}, we infer that $\theta_u^n$ has a locally uniformly bounded positive density with respect to $\omega^n$ over $\Omega:=\Amp(\alpha)\cap \left(X\setminus \mathrm{Supp}(\Delta)\right)$, since $u$ has minimal singularities. Thus, the complex Evans-Krylov method and local Schauder estimates imply that $\theta_u$ is Kähler on $\Omega$ (see \cite[Sec. 14.3-14.4]{GZ17}). 
\end{proof}

\subsubsection{Case $\lambda<0$.}
We now consider the remaining case $\lambda<0$. 
We start by proving the following key control on solution of the (approximating) complex Monge-Ampère equations.

\begin{lem}\label{lem:VeryImp}
    Let $\lambda<0$, let $\phi^+,\phi^-$ be quasi-psh functions such that $e^{(1-\varepsilon)(-\lambda V_\theta+\phi^--\phi^+)}\in L^1(\om^n)$ for any $\varepsilon\in (0,1/4)$, and let $v_\varepsilon\in \PSH(X,\theta)$ be the solution with minimal singularities of
    \begin{equation}
        \label{eqn:MA_Sera}
        \begin{cases}
            \theta_{v_\varepsilon}^n=e^{ (1-\varepsilon)(-\lambda v_\varepsilon+\phi^--\phi^+)}\omega^n,\\
            v_\varepsilon\in \PSH(X,\theta).
        \end{cases}
    \end{equation}
 Then, for any $\psi\in \PSH(X,\theta-\delta\omega)$ such that $\int_X \theta_{\psi}^n>0$, and for any $a>0$ such that $\psi+\frac{a}{-\lambda}\phi^+\in \PSH(X,\theta)$ and such that $\int_X \theta_{\psi+\frac{a}{-\lambda}\phi^+}^n>0$, there exists a uniform constant $A$ depending only on $(\theta,\omega,\psi,\phi^\pm, a,\lambda)$ such that
    \begin{equation}\label{eqn:What we want}
        v_\varepsilon\geq \psi+\frac{a}{-\lambda}\phi^+-A.
    \end{equation}
\end{lem} 
\noindent
The existence of the functions $v_\varepsilon\in \PSH(X,\theta)$ with minimal singularities has been proved in \cite[Thm. 2.3]{DDNL17a}. Observe also that $\int_X \theta_{\psi+\frac{a}{-\lambda}\phi^+}^n>0$ if $a>0$ is small enough by \cite[Thm. 1.2]{DDNL17b}.
\begin{proof}
    Rescaling $\theta, \omega, v_{\varepsilon}, \psi$ and $\delta$ we can and will assume that $\lambda=-1$ to lighten notations.

    \noindent
    Set $\varphi:=P_\theta[\psi+a\phi^+]\in \PSH(X,\theta)$ for $a>0$ small enough so that $\psi+a\phi^+\in \PSH(X,\theta)$ and $\int_X \theta_\varphi^n>0$. 
    By the (proof of the) generalized comparison principle \cite[Prop. 2.2]{BEGZ10} 
    \begin{equation}
        \label{eqn:GCP}
        \int_{\{v<u+C\}}\theta_u^n\leq \int_{\{v<u+C\}}\theta_v^n +\int_X \theta_{\max(u,v)}^n-\int_X \theta_v^n
    \end{equation}
    for any $u,v\in \PSH(X,\theta)$. In particular, as $v_\varepsilon$ has full Monge-Ampère mass, combining the argument in the proof of \cite[Lem. 4.31]{DDNL17b} with \eqref{eqn:GCP} we obtain
    \begin{align*}
        b^n\int_{\{v_\varepsilon<\varphi-t-b\}}\theta_u^n &\leq \int_{\{v_\varepsilon<b u +(1-b)\varphi-t-b\}}\theta_{bu+(1-b)\varphi}^n  \\
        &\leq \int_{\{v_\varepsilon<\varphi-t\}}\theta_{v_\varepsilon}^n+\int_X \theta_{\max\left(v_\varepsilon, b u +(1-b)\varphi - t-b\right)}^n-\int_X \theta_{v_\varepsilon}^n=\int_{\{v_\varepsilon<\varphi-t\}}\theta_{v_\varepsilon}^n
    \end{align*}
    for any $t>0,b\in (0,1)$ and for any $u\in\PSH(X,\theta)$ such that $\varphi\leq u\leq \varphi+1$, where the last equality follows from the fact that $v_\varepsilon$ has minimal singularities since the density in \eqref{eqn:MA_Sera} is in $L^{p_\varepsilon}(\om^n)$ for a certain $p_\varepsilon>1$. We deduce that
    $$
    b^n\Capa_\varphi\left(\{v_\varepsilon<\varphi-t-b\}\right)\leq  \int_{\{v_\varepsilon<\varphi-t\}}\theta_{v_\varepsilon}^n
    $$
    for any $t>0,b\in (0,1)$, where we refer to \cite[Chap. 4]{DDNL23} (and references therein) for the definition and properties of the \emph{generalized Monge-Ampère capacity} $\Capa_\varphi$. From Hölder's inequality we then obtain
    $$
    \int_{\{v_\varepsilon<\varphi-t\}}\theta_{v_\varepsilon}^n\leq \int_{\{v_\varepsilon<\varphi-t\}} e^{(1-\varepsilon)(\varphi+\phi^--\phi^+)}\omega^n\leq \left(\int_{\{v_\varepsilon<\varphi-t\}} e^{\varphi+\phi^--\phi^+}\omega^n\right)^{1-\varepsilon} \omega^n(X)^{\varepsilon}.
    $$
    We next claim that there exists $p>1, C_1$ under control, i.e. only depending on $(\omega,\theta,\psi,\phi^\pm,a)$, such that $\lVert e^{(\varphi+\phi^--\phi^+)}\rVert_{L^p}\leq C_1$. Assuming the claim, from \cite[Lem. 4.30]{DDNL17b} it follows that
    $$
    \int_{\{v_\varepsilon<\varphi-t\}} e^{\varphi+\phi^--\phi^+}\omega^n\leq \frac{C_2}{\left(\int_X \theta_\varphi^n\right)^2} \Capa_\varphi\left(\{v_\varepsilon<\varphi-t\}\right)^2
    $$
    for a constant $C_2$ controlled in terms of the fixed data. Summarizing, setting $g_\varepsilon(t):=\Capa_\varphi\left(\{v_\varepsilon<\varphi-t\}\right)$, we get
    $$
    b^ng_\varepsilon(t+b)\leq C_3 g_\varepsilon(t)^{2(1-\varepsilon)}\leq C_4 g_{\varepsilon}(t)^{3/2}
    $$
    for any $t>0, b\in (0,1)$ for uniform constants $C_3,C_4>0$. Thus, \cite[Lem. 2.4]{EGZ09} gives $C_5>0$ such that $g_\varepsilon(C_5)=0$ for any $\varepsilon\in (0,1/4)$, i.e.
    $v_\varepsilon\geq \varphi-C_5$ for any $\varepsilon\in (0,1/4)$, which yields \eqref{eqn:What we want}.

    \noindent
    It remains to prove the claim. If $a\geq 1$ then by Hölder's inequality
    \begin{align*}
        \int_X e^{p(\varphi+\phi^--\phi^+)}\omega^n & \leq \left(\int_X e^{2p(\varphi-\psi-a\phi^+)}\omega^n\right)^{1/2} \left(\int_X e^{2p(\psi+\phi^-+(a-1)\phi^+)}\omega^n\right)^{1/2}\\
        &\leq e^{p\sup_X (\psi+\phi^-+(a-1)\phi^+)}\left(\int_X e^{2p(\varphi-\psi-a\phi^+)}\omega^n\right)^{1/2}
    \end{align*}
    for any $p>1$. Then, by \cite[Prop. 2.5]{DZ22}, $\int_X e^{2p(\varphi-\psi-a\phi^+)}\omega^n<+\infty$ as $P_\theta[\psi+a\phi^+]=\varphi$.

    \noindent
    Now suppose that $a\in (0,1)$, let $0<c<a$, fix $p>1$ such that $\tilde{p}:=\frac{1-c}{(1-a)p}>1$ and let $\tilde{q}$ such that $\frac{1}{\tilde{p}}+\frac{1}{\tilde{q}}=1$. Again by Hölder's inequality
    \begin{align*}
        \int_X e^{p(\varphi+\phi^--\phi^+)}\omega^n & \leq \left(\int_X e^{p\tilde{q}(\varphi-\psi-a\phi^+)}\omega^n\right)^{1/\tilde{q}} \left(\int_X e^{\frac{1-c}{1-a}(\psi+\phi^-)-(1-c)\phi^+}\omega^n\right)^{1/\tilde{p}}\\
        &\leq \left(\int_X e^{p\tilde{q}(\varphi-\psi-a\phi^+)}\omega^n\right)^{1/\tilde{q}}e^{ap\sup_X (\psi+\phi^-)}\left(\int_X e^{(1-c)(\psi+\phi^--\phi^+)}\omega^n\right)^{1/\tilde{p}}.
    \end{align*}
    As by hypothesis $e^{(1-c)(V_\theta+\phi^--\phi^+)}\in L^1(\om^n)$ and, as said above, $e^{s(\varphi-\psi-a\phi^+)}\in L^1(\omega^n)$ for any $s>1$, we deduce that $\int_X e^{p(\varphi+\phi^--\phi^+)}\omega^n<+\infty$, which concludes the proof of the claim.
\end{proof}
\noindent
Next, the following well-known result gives uniqueness.
\begin{prop}[{\cite[Lem. 2.5]{DDNL17a}, \cite[Prop. 6.3]{BEGZ10}}]
\label{prop:Uniqueness}
    Let $\lambda<0$ and assume that $u_1,u_2\in\PSH(X,\theta)$ satisfy $\int_X\theta_{u_1}^n=\int_X\theta_{u_2}^n=\Vol(\alpha)$ and they are two solutions to the complex Monge-Ampère equation
    $$
    \begin{cases}
        \theta_u^n=e^{-\lambda u+\phi^--\phi^+}\om^n,\\
        u\in\PSH(X,\theta),
    \end{cases}
    $$
    where $\phi^{\pm}$ are q-psh functions. Then $u_1=u_2$.
\end{prop}
\noindent
We can now prove our main result in the case when $\lambda<0$.
\begin{thm}\label{thm:General_Type}
    Let $\alpha$ be a big cohomology class and let $(X,\Delta)$ be a log pair  such that $c_1(X,\Delta)=\lambda \alpha$ for $\lambda<0$. Then $\alpha$ admits a unique log Kähler-Einstein metric for $(X,\Delta)$ if and only if the twisted log pair $(X,\Delta+\lambda\alpha)$ is log canonical.

    \noindent
    In particular, if $X$ is of general type then it admits a unique Kähler-Einstein metric.
\end{thm}
\begin{proof}
    \textbf{Step 1: From the existence of a weak log Kähler-Einstein metric to the log canonicity of $(X,\Delta+\lambda\alpha)$.}
    If $T=\theta_u$ is a weak log K\"ahler-Einstein metric for $(X,\Delta)$ then $u$ solves \eqref{eqn:MA_lambda_non_zero} and with the same notation of Lemma \ref{lem:Weak_Log_KE_vs_CMAE}, $\nu(X)<+\infty$ for $\nu:=e^{-\lambda u+\phi_\Delta^--\phi_\Delta^+-\rho}\omega^n$. Thus, for any $\varepsilon>0$ small enough, by Hölder's inequality we get
    \begin{equation}
        \label{eqn:Log_Canonical}
        \int_Xe^{(1-\varepsilon)(-\lambda V_\theta +\phi^-_\Delta-\phi^+_\Delta)}e^{-\rho}\omega^n\leq \nu(X)^{1-\varepsilon} \left(\int_X e^{p_\varepsilon(V_\theta-u)}e^{-\rho}\omega^n\right)^{\varepsilon}
    \end{equation}
    where $p_\varepsilon=\frac{-\lambda(1-\varepsilon)}{\varepsilon}>1$, and it remains to check that $\int_X e^{p_\varepsilon(V_\theta-u)}e^{-\rho}\omega^n<+\infty$. But, letting $\mu_p:=e^{e^{p V_\theta-\rho}}\om^n$, by \cite[Prop. 2.5]{DZ22} it follows that
    $$
    \sup\left\{t>0\, : \, \int_X e^{-t u}d\mu_p<+\infty\right\}=\sup\left\{t>0\, : \, \int_X e^{-t V_\theta}d\mu_p<+\infty\right\}>p
    $$
    where the last inequality is a consequence of the fact that $\int_X e^{-t V_\theta}d\mu_p=\int_Xe^{(p-t)V_\theta-\rho}\om^n<+\infty$ if $0<t-p\ll 1$ is small enough.

    \noindent
    \textbf{Step 2: From $(X,\Delta+\lambda \alpha)$ log canonical to the existence of a unique weak log Kähler-Einstein metric.}
    For any $\varepsilon\in (0,1)$ let $u_\varepsilon$ be the solution with full Monge-Ampère mass to the complex Monge-Ampère equation
    \begin{equation}
        \label{eqn:CMAE_varepsilon_k}
        \begin{cases}
            \theta_{u_\varepsilon}^n=e^{(1-\varepsilon)\left(-\lambda u_\varepsilon+\phi_\Delta^--\phi_\Delta^+\right)}e^{-\rho}\omega^n\\
            u_\varepsilon\in \PSH(X,\theta).
        \end{cases}
    \end{equation}
    Note that such solutions exist thanks to \cite[Thm. 2.3]{DDNL17a} since $\left(X,(1-\varepsilon)(\Delta+\lambda \alpha)\right)$ is Klt. Letting $\varphi_\varepsilon:=u_\varepsilon-\sup_X u_\varepsilon\in \PSH(X,\theta)$ and $\varphi\in \PSH(X,\theta)$ be a weak limit of a subsequence $\varphi_k:=\varphi_{\varepsilon_k}$ for $\varepsilon_k\to 0$, by Fatou's Lemma we obtain
    $$
    0<\int_X e^{\left(-\lambda \varphi+\phi_\Delta^--\phi_\Delta^+\right)}e^{-\rho}\omega^n\leq \liminf_{k\to +\infty}\int_X e^{(1-\varepsilon_k)\left(-\lambda \varphi_k+\phi_\Delta^--\phi_\Delta^+\right)}e^{-\rho}\omega^n=\Vol(\alpha)\liminf_{k\to +\infty}e^{(1-\varepsilon_k)\lambda\sup_X u_{\varepsilon_k}},
    $$
    i.e. $\sup_X u_{\varepsilon_k}$ is uniformly bounded from above. By Lemma \ref{lem:VeryImp}, for $k\gg 1$ large, $\sup_X u_{\varepsilon_k}$ is also uniformly bounded from below, so, unless considering a further subsequence, we can and will assume $u_k:=u_{\varepsilon_k}$ converges to $u\in \PSH(X,\theta)$. Observe that the same Lemma \ref{lem:VeryImp} gives $u\succcurlyeq \psi+\frac{a}{-\lambda}\phi_\Delta^+$ for any $\psi\in \PSH(X,\theta)$ such that $\theta_{\psi}\geq \delta \omega$ for some $\delta$ and for any $a>0$ small enough. In particular
    $$
    \int_X \theta_u^n\geq \lim_{a\to 0}\int_X \theta_{\psi+\frac{a}{-\lambda}\phi_\Delta^+}^n=\int_X \theta_{\psi}^n,
    $$
    where the equality follows from \cite[Thm. 2.6]{DDNL23}. Replacing $\psi$ by a sequence $\psi_k$ such that $\int_X \theta_{\psi_k}^n\to \Vol(\alpha)$ we deduce that $u$ has full Monge-Ampère mass. Therefore to prove that $\theta_u$ is a weak log Kähler-Einstein metric it remains to show that $\theta_u^n=e^{-\lambda u+\phi^-_\Delta-\phi^+_\Delta-\rho}\omega^n$. In order to prove it, we need to recall a variational approach. Let $E:\PSH(X,\theta)\to \R\cup\{-\infty\}$ be the \emph{Monge-Ampère energy}, which is defined as
    $$
    E(u):=\frac{1}{n+1}\sum_{j=0}^n\int_X (u-V_\theta)\theta_u^j\wedge \theta_{V_\theta}^{n-j} 
    $$
    if $u$ has relatively minimal singularities and as $E(u):=\lim_{j\to +\infty} E\left(\max(u,V_\theta-j)\right)$ otherwise \cite[Sec. 2]{BEGZ10}. The set of finite energy potentials $\mathcal{E}^1(X,\theta)$ is given by $\theta$-psh functions with full Monge-Ampère mass such that $E(u)>-\infty$. The function $u_k$ then maximizes the functional $\mathcal{F}_k:\mathcal{E}^1(X,\theta)\to \R$ given as
    $$
    \mathcal{F}_k(v):=E(v)+\frac{1}{\lambda(1-\varepsilon_k)}\int_X e^{(1-\varepsilon_k)\left(-\lambda v+\phi_\Delta^--\phi_\Delta^+\right)}e^{-\rho}\omega^n
    $$
    (see \cite[Sec. 2.2.1]{DDNL17a}). Set $\mathcal{F}:\mathcal{E}^1(X,\theta)\to \R\cup \{-\infty\}$ as
    $$
    \mathcal{F}(v):=E(v)+\frac{1}{\lambda}\int_X e^{-\lambda v +\phi_\Delta^--\phi_\Delta^+-\rho}\omega^n,
    $$
    and observe that $\mathcal{F}\not\equiv -\infty$ by Lemma \ref{lem:Berman_Guenancia} below.
    Fatou's Lemma and the upper semicontinuity of the Monge-Ampère energy with respect to the $L^1$-topology \cite[Prop. 2.10]{BEGZ10} give
    $$
    \mathcal{F}(u)\geq \limsup_{k\to +\infty} \mathcal{F}_k(u_k)\geq \limsup_{k\to +\infty}\mathcal{F}_k(v)=\mathcal{F}(v)
    $$
    for any $v\in \mathcal{E}^1(X,\theta)$. This implies $u\in \mathcal{E}^1(X,\theta)$ and that $u$ maximizes $\mathcal{F}$. The argument in \cite[Thm. 4.22]{DDNL17b} then leads to the required equality $\theta_u^n=e^{-\lambda u +\phi_\Delta^--\phi_\Delta^+-\rho}\omega^n$, which in turn concludes the proof of this Step since the uniqueness of weak log Kähler-Einstein has been already proved in Proposition \ref{prop:Uniqueness}.

    \noindent
    \textbf{Step 3: Weak log Kähler-Einstein metrics are log Kähler-Einstein metrics.}
    Let $\theta_u$ be a weak log K\"ahler-Einstein metric. By Lemma \ref{lem:Weak_Log_KE_vs_CMAE}, and with the same notations, unless translating $u$, we then know that
    $$
    \theta_u^n=e^{-\lambda u+\phi_\Delta^--\phi_\Delta^+-\rho}\om^n.
    $$
    Let then $\varepsilon_k\to 0$ and let $u_k\in\PSH(X,\theta)$ be the solutions of the complex Monge-Ampère equations \eqref{eqn:CMAE_varepsilon_k} for $\varepsilon=\varepsilon_k$. By what observed in Step 2, $u_k\to u$ weakly (unless passing to a subsequence). Thus, the strategy is to show that $u_k$ is smooth on $\Omega:=\Amp(\alpha)\cap \left(X\setminus \mathrm{Supp}(\Delta)\right)$ and that
    \begin{equation}
        \label{eqn:Schauder}
        \theta_{u_k}\leq C_1e^{-C_2\phi_\Delta^+-C_3\phi_\Delta^--C_4\psi_{\mathrm{nK}}}\om
    \end{equation}
    on $\Omega$, where $\psi_{\mathrm{nK}}\in \mA^K(X,\theta)$ is such that $\mathrm{E}_+(\psi_{\mathrm{nK}})=\mathrm{E}_{\mathrm{nK}}(\alpha)$. Indeed, this would imply that $\theta_u\leq C_1e^{-C_2\phi_\Delta^+-C_3\phi_\Delta^--C_4\psi_{\mathrm{nK}}}\om$, which in turn would give that $\theta_u$ is K\"ahler on $\Omega$ by complex Evans-Krylov method and local Schauder estimates (see \cite[Sec. 14.3-14.4]{GZ17}), since $u$ is uniformly locally bounded on $\Omega$ thanks to Lemma \ref{lem:VeryImp}.

    \noindent
    For any $k\in \N$, since the density $e^{(1-\varepsilon_k)\left(-\lambda u_k +\phi^-_\Delta-\phi^+_\Delta\right)}$ is in $L^{p_k}(\om^n)$ for some $p_k>1$ small enough, we can approximate the functions $u_k,\phi_\Delta^{\pm}$ by smooth functions $u_{k,j}, \phi^{\pm}_{\Delta,j}$, as seen in the Step 3 of the proof of Theorem \ref{thm:MT}, to get
    \begin{equation}\label{eqn:Again_Again}
        \theta_{v_{k,j}}\leq D_k e^{-(1-\varepsilon_k)\phi^+_{\Delta,j}-C_5 \psi_{\mathrm{nK}}}\theta_{\psi_\mathrm{nK}}
    \end{equation}
    over $\Amp(\alpha)$.
    Here the constant $C_5$ is uniform (in $k$ and in $j$), $D_k$ is uniform in $j$, while $v_{k,j}\in \PSH(X,\theta)$ solves
    $$
    \begin{cases}
        \theta_{v_{k,j}}^n=e^{(1-\varepsilon_k)\left(-\lambda u_{k,j}+\phi^-_{\Delta,j}-\phi^+_{\Delta,j}+c_{k,j}\right)},\\
        v_{k,j}\in \PSH(X,\theta), \sup_X v_{k,j}=\sup_X u_k,
    \end{cases}
    $$
    for $c_{k,j}$ normalizing constants that converge to $0$ as $j\to +\infty$. By construction we then know that $v_{k,j}\to u_k$ weakly by Theorem \ref{thm:Stability} (i.e. \cite[Thm. C]{GZ12}) since the densities have uniform $L^{\frac{p_k+1}{2}}(\om^n)$-norm (cf. Step $3$ of the proof of Theorem \ref{thm:MT}). Thus, letting $j\to +\infty $ in \eqref{eqn:Again_Again}, it follows that
    \begin{equation}\label{eqn:Againnnn}
        \theta_{u_k}\leq D_k e^{-(1-\varepsilon_k)\phi_\Delta^+-C_5\psi_{\mathrm{nK}}}\theta_{\psi_\mathrm{nK}}
    \end{equation}
    over $\Amp(\alpha)$. 
    Next, setting $\psi:=\psi_{\mathrm{nK}}+a\phi^+_\Delta+a\phi_\Delta^-$, we have
    $$
    \theta_{\psi}\geq \delta \om + a\ddc (\phi^+_\Delta+\phi^-_\Delta) \geq (\delta-2aC_6)\om
    $$
    for any $a>0$ where $C_6>0$ is such that $\phi^{\pm}_\Delta\in \PSH(X,C_6\om)$. Thus, we can choose $a>0$ small so that have $\psi\in \PSH\left(X,\theta-\frac{\delta}{2}\om\right)$. This clearly implies that $\theta_\psi$ is K\"ahler on $\Omega$.
    Then, setting $\phi_k^{\pm}:=(1-\varepsilon_k)\phi^{\pm}_\Delta, v_k:=-\lambda(1-\varepsilon_k)u_k$ we have that there exist a uniform constant $C_7>0$ such that $\phi_k^{\pm},v_k\in \PSH(X,C_7\om)$ and such that $\sup_X (v_k+\phi_k^-)<C_7$ for any $k\gg 1$ large. Thus, since $\theta_\psi, \theta_{u_k}$ are both K\"ahler forms on $\Omega$ and $\theta_\psi$ extends to a K\"ahler form on  suitable higher model, from the Siu's inequality it follows that
    $$
    \Delta_{\theta_{u_k}}\left(\log \tr_{\theta_\psi}\theta_{u_k}\right)\geq -\frac{\tr_{\theta_\psi}\left(\Ric(\theta_{u_k})\right)}{\tr_{\theta_\psi}\left(\theta_{u_k}\right)}-C_8 \tr_{\theta_{u_k}}(\theta_\psi)
    $$
    on $\Omega$. We can then perform the same computation as in Step 1 of Theorem \ref{thm:MT} to get
    $$
    \Delta_{\theta_{u_k}}\left(\log \tr_{\theta_\psi}\left(\theta_{u_k}\right)+\phi^+_k+C_9\left(\psi-u_k\right)\right)\geq -C_9 n + C_{10}\tr_{\theta_{u_k}}(\theta_\psi)
    $$
    on $\Omega$ for uniform constants $C_9,C_{10}$. Moreover, since over $\Omega$ we have
    $$
    \theta_{\psi_{\mathrm{nK}}}=\theta_\psi+a\tau_\Delta^++a\tau_\Delta^-\leq \theta_\psi +a C_{11}\om\leq C_{12}\theta_{\psi}
    $$
    combining \eqref{eqn:Againnnn} with the fact that $u_k\geq V_\theta-D_k'$, it follows that
    \begin{multline}\label{eqn:Sera}
        H_k:=\log \tr_{\theta_\psi}\left(\theta_{u_k}\right)+\phi_k^++C_9(\psi-u_k)\leq \log D_k+\log C_{12}+C_9(\psi-u_k)-C_5\psi\\
        \leq \log D_k+\log C_{12} +C_9D_k' +(C_9-C_5)\psi-C_9V_\theta.
    \end{multline}
    But we also know that there exists a constant $0<c<1$ such that $c\psi\in \PSH(X,\theta)$ since
    $$
    \theta_{c\psi}=c(\theta_\psi)+(1-c)\theta\geq c\delta \om+(1-c)\theta\geq 0
    $$
    if $c$ is close to $1$. Thus $V_\theta\geq c\psi-c\sup_X \psi$, and from \eqref{eqn:Sera} we get
    $$
    H_k\leq \log D_k+\log C_{12}+C_9D_k'+\left(C_9-C_5-C_9c\right)\psi+C_9\sup_X \psi.
    $$
    As $C_9$ can be chosen to be very large independently of $C_5$, $ c$, and $\psi\to -\infty$ on $X\setminus\Omega=\mathrm{Supp}(\Delta)\cup \mathrm{E}_{\mathrm{nK}}(\alpha)$, we obtain that $H_k$ admits a maximum point $x_k\in \Omega$ for any $k\gg 1$ large. Then by the maximum principle and proceeding as in Step 1 of Theorem \ref{thm:MT} we arrive at
    \begin{equation}
        \label{eqn:Combining_1}
        \tr_{\theta_\psi}\left(\theta_{u_k}\right)\leq C_{13}e^{-\phi_k^++C_{14}(\psi-u_k)(x_k)+C_{14}(u_k-\psi)},
    \end{equation}
    cf. \eqref{eqn:Trap}. We now need to control $\psi-u_k$ from above since any subsequence of $\{x_k\}_{k\in\N}$ may a priori converge to a point in $X\setminus\Omega$. 

    \noindent
    Since $\psi\in \PSH\left(X,\theta-\frac{\delta}{2}\om\right), $ there exists $0<b<1$ such that $b\psi\in \PSH\left(X,\theta-\frac{\delta}{4}\om\right)$. Thus, if $k\gg 1$ is large enough by Lemma \ref{lem:VeryImp} we get that for any $d>0$ small there exists a constant $A_d>0$ such that
    \begin{equation}\label{eqn:Combining_2}
        \psi-u_k\leq (1-b)\psi-\frac{d}{-\lambda}\phi_\Delta^++A_d=(1-b)\psi_{\mathrm{nK}}+(1-b)a \phi^-_\Delta +\left((1-b)a-\frac{d}{-\lambda}\right)\phi_\Delta^++A_d.
    \end{equation}
    Choosing $0<d<(1-b)(-\lambda a)$ and combining \eqref{eqn:Combining_1} with \eqref{eqn:Combining_2}, we obtain
    \begin{equation}\label{eqn:GGG}
        \tr_{\theta_\psi}\left(\theta_{u_k}\right)\leq C_{15}e^{-\phi^+_k+C_{14}(u_k-\psi)}\leq C_{16}e^{-\phi^+_\Delta-C_{14}\psi},
    \end{equation}
    where the last inequality follows from $\sup_X u_k$ uniformly bounded and $\phi_k^+=(1-\varepsilon_k)\phi_\Delta^+\succcurlyeq \phi_\Delta^+$. Observe then that, over $\Omega$, we have
    \begin{equation}
        \label{eqn:HHH}
        \theta_{\psi}=\theta_{\psi_{\mathrm{nK}}}-a\tau_\Delta^+-a\tau_\Delta^-\leq \theta_{\psi}+C_{17}\om\leq C_{18} e^{-C_{19}\psi_{\mathrm{nK}}}\om,
    \end{equation}
    where the last inequality follows from Proposition \ref{prop:Bound_Lap}.
    Hence, combining \eqref{eqn:GGG} and \eqref{eqn:HHH} we obtain \eqref{eqn:Schauder}, which, as observed before, concludes the proof.
\end{proof}

\begin{lem}\label{lem:Berman_Guenancia}
    Let $\alpha=\{\theta\}$ be a big cohomology class, $\lambda<0$ and let $\Delta=\Delta^+-\Delta^-$ be an $\R$-divisor such that $(X,\Delta+\lambda\alpha) $ is log canonical. Then there exists $v\in \mathcal{E}^1(X,\theta)$ such that
    $
    e^{-\lambda v+\phi_\Delta^--\phi_\Delta^+}\in L^1(\om^n)
    $
    where $\phi_\Delta^+,\phi_\Delta^-$ are quasi-psh functions such that $\tau^\pm+\ddc \phi_\Delta^\pm=[\Delta^\pm]$ for suitable smooth closed forms $\tau^\pm$.
\end{lem}
\noindent
The finite energy class $\mathcal{E}^1(X,\theta)$ was briefly recalled in the proof of Theorem \ref{thm:General_Type}. Lemma \ref{lem:Berman_Guenancia} is inspired and extends \cite[Lem. 3.3]{BG14}.
\begin{proof}
    Unless replacing $\alpha$ by $-\lambda \alpha$, $\theta$ by $-\lambda \theta$ and $v$ by $-\lambda v$ we can and will assume that $\lambda=-1$.
    Passing to a log resolution $\pi: Y\to X$ of the log pair $(X,\Delta)$ we get a simple normal crossing divisor $\Delta_Y=\Delta_Y^+-\Delta_Y^-$ given as difference of effective divisors with no common prime divisors such that
    $
    K_Y+\Delta_Y=\pi^*(K_X+\Delta).
    $
    Write also $\Delta_Y^+:=\sum_j a_j F_j^+$ for prime divisors $F_j^+$, $a_j>0$. The hypothesis $(X,\Delta-\alpha)$ log canonical necessarily implies that $a_j-\nu(V_\theta\circ \pi,F_j^+)\leq 1$ for any $j$. Consider the class $\beta:=\pi^*\alpha-\sum_j \nu(V_\theta\circ \pi,F_j^+)\{F_j^+\}$, which by what recalled in subsection \ref{ssec:Lelong_Siu} is big, and fix $\tau\in \beta$ smooth closed $(1,1)$-form. Observe also that, setting
    $$
    \tilde{\Delta}_Y:=\Delta_Y-\sum_j\nu(V_\theta\circ \pi, F_j^+)F_j^+,
    $$ 
    the pair $(Y,\tilde{\Delta}_Y)$ is now log canonical (as signed divisor) since $\tilde{\Delta}_Y$ is simple normal crossing and has all the coefficients $\leq 1$. Write $\tilde{\Delta}_Y=\tilde{\Delta}_Y^+-\tilde{\Delta}_Y^-$ as difference of effective divisors with no common prime divisors. Let then $\sigma^{\pm}\in \{\tilde{\Delta}_Y^\pm\}$ be smooth representatives, and $\varphi^{\pm}\in \PSH(Y,\sigma^\pm)$ such that $[\tilde{\Delta}_Y^\pm]=\sigma^{\pm}+\ddc \varphi^{\pm}$. We then claim that there exists $v\in \mathcal{E}^1(Y,\tau)$ such that
    \begin{equation}\label{eqn:Claim}
        e^{v+\varphi^--\varphi^+}\in L^1(\om_Y^n)
    \end{equation}
    for a K\"ahler form $\om_Y$ on $Y$. Letting $\phi_j$ quasi-psh functions associated to $[F_j]$ such that $\tilde{u}:=v+\sum_j\nu(V_\theta\circ \pi,F_j)\phi_{F_j}\in \PSH(Y,\pi^*\theta)$, we would have $\tilde{u}=u\circ \pi$ for a function $u\in \PSH(X,\theta)$ and
    $$
    \int_X e^{u+\phi^-_\Delta-\phi^+_\Delta}\om^n\leq C_1 \int_Y e^{v+\varphi^--\varphi^+}\om_Y^n,
    $$
    by construction, i.e. $e^{u+\phi^-_\Delta-\phi^+_\Delta}\in L^1(\om^n)$ by \eqref{eqn:Claim}. Moreover, by the properties of the Siu Decompositions (cf. subsection \ref{ssec:Lelong_Siu}), we also have $\tilde{u}\in \mathcal{E}^1(Y,\pi^*\theta)$, which gives $u\in \mathcal{E}^1(X,\theta)$. It then remains to prove the claim \eqref{eqn:Claim}.

    \noindent
    We want to adapt the proof in \cite[Lem. 3.3]{BG14}. Thus, let $\chi:\R_{\leq 0}\to \R_{\leq 0}$ such that $\chi(t):=-(-t)^\alpha$ for $\alpha\in(0,1)$ to be determined later. Since $\chi$ is non-decreasing, convex, $\chi'(t)\leq \alpha< 1 $ for any $t\leq -1$, we obtain that $V_\tau+\chi(w-V_\tau)\in \PSH(Y,\tau)$ for any $w\in \PSH(Y,\tau)$ such that $\sup_Y w\leq -1$ (i.e. $\sup_Y(w-V_\tau)\leq -1$). Then, as $\beta$ is big, there exists $m\in\N_{>0}$ large enough such that the class $\gamma:=m\beta-\{\tilde{\Delta}_Y^+\}$ is pseudoeffective. In particular, setting $\gamma\ni \eta:=m\tau-\sigma^+$ and $\tilde{w}\in \PSH(Y,\gamma)$, we have
    $$
    \gamma_{\tilde{w}}+ [\tilde{\Delta}^+]=m \tau + \ddc(\tilde{w}+\varphi^+),
    $$
    i.e. $w:=\frac{1}{m}\left(\tilde{w}+\varphi^+\right)\in \PSH(Y,\tau)$ and up to adding a constant, we can and will suppose that $w\leq -1$. Therefore, by what was mentioned above, the function $v:=V_\tau+\chi(w-V_\tau)\in \PSH(Y,\tau)$. We want to show that $v\in \mathcal{E}^1(Y,\tau)$ and that the claim \eqref{eqn:Claim} holds.

    \noindent
    Assuming without loss of generality that $\varphi^+\leq -1, \tilde{w}\leq-1$. Thus proceeding as in \cite[Lem. 3.3]{BG14} and exploiting the monotonicity of $\chi$ we have
    $$
    v=V_\tau +\chi(w-V_\tau)\leq \chi(w)\leq \chi\left(\frac{1}{m}\varphi^+\right)\leq -(n+1)\log\left(-\frac{1}{m}\varphi^+\right)+C_2
    $$
    for a constant $C_2>0$. Therefore, using that $\varphi^+=\sum_j a_j\log \lvert s_j \rvert_{h_j}^2$ for suitable hermitian metrics $h_j$ on line bundles $\mathcal{O}_Y(G_j)\to Y$, where $G_j$ are simple normal crossing divisors, holomorphic sections $s_j$ and coefficients $a_j$, we have
    \begin{equation}
        \label{eqn:Yacine}
        e^{v+\varphi^--\varphi^+}\leq e^{C_2} e^{\varphi^--\varphi^+-(n+1)\log\left(-\frac{1}{m}\varphi^+\right)}\leq \frac{C_3}{\left(\prod_{j}\lvert s_j\rvert^{2a_j}_{h_j}\right)\left(-\frac{1}{m}\sum_j a_j \log \lvert s_j\rvert_{h_j}^2\right)^{n+1}}.
    \end{equation}
    But since the coefficients $a_j\leq 1$ and the prime divisors $G_j$ are simple normal crossing, by a local calculation as in \cite[Lem 3.3]{BG14} we infer that the right-hand side in \eqref{eqn:Yacine} belongs to $L^1(\om_Y^n)$.

    \noindent
    Following the proof of \cite[Lem. 3.3]{BG14}, denoting by $\mathrm{Cap}_\theta$ the \emph{Monge-Ampère capacity} (see \cite{Kol98,GZ05, BEGZ10}), the inclusions
    $$
    \left\{v<V_\tau-t\right\}=\left\{\chi(w-V_\tau)<-t\right\}=\left\{w<V_\tau-t^{1/\alpha}\right\}
    $$
    leads to $\mathrm{Cap}_\tau\left(\left\{v<V_\tau-t\right\}\right)\leq \mathrm{Cap}_\tau\left(\left\{w<V_\tau-t^{1/\alpha}\right\}\right)\leq \frac{C_w}{t^{1/\alpha}}$, where the last inequality is given by a generalization to the big setting of \cite[Prop. 2.6]{GZ05}, as $w\in \PSH(Y,\tau)$. Thus, if $\alpha<\frac{1}{n+1}$ gives
    $$
    \int_0^\infty t^n\mathrm{Cap}_\theta\left(\left\{v<V_\tau-t\right\}\right)<+\infty.
    $$
    Hence, \cite[Lem. 2.9]{BBGZ13} implies $v\in\mathcal{E}^1(Y,\tau)$ and concludes the proof.
\end{proof}

\begin{rmk}\label{rmk:LKE}
   The proofs of Theorems \ref{thm:CY_Case} and \ref{thm:Fano} also show that the \emph{flat} and \emph{positively curved} log K\"ahler-Einstein metrics $\theta_u$ have a global Laplacian estimate
    $$
    \theta_u\leq C_1 e^{-\phi_\Delta^+-C_2\psi_{\mathrm{nK}}}\om
    $$
    on $\Amp(\alpha)$ for suitable constants $C_1,C_2$, q-psh function $\phi^+_\Delta$ encoding the positive part $\Delta^+$ of the boundary $\Delta=\Delta^+-\Delta^-$, and $\psi_{\mathrm{nK}}\in \mA^K(X,\theta)$ as in Theorem \ref{thm:MT}. 
    
    \noindent
    By contrast, the \emph{negatively curved} log K\"ahler-Einstein metrics $\theta_u$ of Theorem \ref{thm:General_Type} satisfy
    $$
    \theta_u\leq C_1 e^{-C_2\phi_\Delta^+-C_3\phi_\Delta^--C_4\psi_{\mathrm{nK}}}\om
    $$
    on $\Amp(\alpha)\cap \left(X\setminus \mathrm{Supp}(\Delta)\right)$ for suitable constants $C_1,C_2,C_3,C_4$.
\end{rmk}

{\footnotesize
\bibliographystyle{acm}
\bibliography{main}
}
\end{document}